\pdfoutput=1
\documentclass[11pt, a4paper]{article}
\usepackage[a4paper,marginparwidth=2cm, scale=0.75, heightrounded]{geometry}
\usepackage[utf8]{inputenc} %
\usepackage{scrextend}
\usepackage[main=english]{babel}
\usepackage{graphicx}
\usepackage[labelfont=bf]{caption}
\usepackage{subcaption}
\usepackage{amsthm,amsmath,mathtools,amssymb,amsfonts,multicol}
\usepackage{bm}
\usepackage{longtable}
\usepackage{mathrsfs}
\usepackage{tikz-cd}
\usepackage{marvosym}
\usepackage{array}
\usepackage{slashed}
\usepackage[autostyle=true]{csquotes}
\usepackage[final]{microtype}
\usepackage{setspace}
\usepackage[pdfusetitle, linktocpage, hypertexnames=false]{hyperref}
\usepackage{xcolor}
\usepackage{todonotes}
\usepackage{comment}
\usepackage{xfrac}
\usepackage[shortlabels]{enumitem}
  \newlist{myenumi}{enumerate}{1}
  \newlist{myenuma}{enumerate}{1}
\usepackage{ifluatex}
\ifluatex
   \usepackage{fontspec}
   \usepackage{unicode-math}
\else
  \usepackage{lmodern}
  \usepackage[T1]{fontenc}
\fi
\usepackage[backend=biber,
            citestyle=alphabetic,
            bibstyle=alphabetic,
            maxnames=5,
            maxbibnames=9,
            maxcitenames=3, 
            maxalphanames = 4,
            url=false,
            urldate=comp,
            doi=true,
            isbn=false,
            giveninits=true,
            eprint=false,
            noerroretextools]{biblatex}

\bibliography{literatur.bib}
\AtEveryBibitem{\clearfield{month}}
\AtEveryBibitem{\clearfield{day}}
\AtEveryBibitem{\clearlist{language}}
\theoremstyle{plain}

\newtheorem{thm}{Theorem}[section]
\newtheorem*{thm*}{Theorem}
\newtheorem{lem}[thm]{Lemma}
\newtheorem*{lem*}{Lemma}
\newtheorem*{claim*}{Claim}
\newtheorem{cor}[thm]{Corollary}
\newtheorem{prop}[thm]{Proposition}

\theoremstyle{definition}

\theoremstyle{remark}

\newtheorem{rem}[thm]{Remark}

\newtheorem*{nota*}{Notation}

\newtheorem*{const*}{Construction}
\newtheorem{setup}[thm]{Setup}

\theoremstyle{plain}

\newtheorem*{que*}{Open Question}

\newtheorem{prethm}{Theorem}

\theoremstyle{definition}

\newtheorem{predef}[prethm]{Definition}
\newtheorem{prerem}[prethm]{Remark}
\newtheorem{preex}[prethm]{Example}

\theoremstyle{remark}

\numberwithin{equation}{section}
\usepackage[noabbrev]{cleveref} %
\crefname{figure}{Figure}{Figures}
\crefname{nota}{Notation}{Notations}
\crefname{table}{Table}{Tables}
\crefname{que}{Open Question}{Open Questions}
\crefname{thm}{Theorem}{Theorems}
\crefname{lem}{Lemma}{Lemmas}
\crefname{defi}{Definition}{Definitions}
\crefname{cor}{Corollary}{Corollaries}
\crefname{prop}{Proposition}{Propositions}
\crefname{ex}{Example}{Examples}
\crefname{setup}{Setup}{Setups}
\crefname{rem}{Remark}{Remarks}
\crefname{const}{Construction}{Constructions}
\crefname{conj}{Conjecture}{Conjectures}
\crefname{section}{Section}{Sections}
\crefname{chapter}{Chapter}{Chapters}
\crefname{appendix}{Appendix}{Appendices}
\crefdefaultlabelformat{#2\textup{#1}#3}
\creflabelformat{enumi}{(#2#1#3)}
\crefname{prethm}{Theorem}{}
\crefname{prerem}{Remark}{}
\crefname{predef}{Definition}{}
\crefname{precor}{Corollary}{}
\crefname{preex}{Example}{}
\crefname{prelem}{Lemma}{}
\crefname{pregen}{Principle}{}
\crefname{guide}{Guideline}{}
\usepackage{xparse}
\usepackage{autonum} 
\usepackage{thomasmacros}
\NewDocumentCommand{\SpinBdl}{}{\mathcal{S}}
\NewDocumentCommand{\Dirac}{}{\mathcal{D}}
\DeclareMathOperator{\CalOp}{\mathcal{B}}
\renewcommand{\epsilon}{\varepsilon}
\newcommand{\ue}{u_\epsilon}
\newcommand{\ve}{v_\epsilon}
\renewcommand{\phi}{\varphi}

\newcommand{\tensgr}{\mathbin{\widehat{\otimes}}}

\newcommand{\slfrac}[2]{\left.#1\middle/#2\right.}

\DeclareMathOperator{\divergence}{\mathrm{div}}

\newcommand\restrict[2]{#1\raisebox{-.2ex}{$|$}\raisebox{-0.6ex}{}_{#2}}
\DeclarePairedDelimiterX\pairing[2]{\langle\mkern-5mu\langle}{\rangle\mkern-5mu\rangle}{#1\mkern2mu,#2}
\newcommand{\width}{\mathrm{width}}
    \everydisplay\expandafter{\the\everydisplay
      \addtolength{\abovedisplayskip}{0pt plus 2pt minus 1pt}%
      \addtolength{\belowdisplayskip}{0pt plus 2pt minus 1pt}%
    }
   \allowdisplaybreaks[4]
\setlist{topsep=6pt plus 2pt minus 2pt, partopsep=0pt, itemsep=4pt, parsep=0pt}
\setlist[enumerate]{label=\upshape(\arabic*), ref=\arabic*}
\setlist[myenumi]{label=\upshape(\roman*), ref=\roman*}
\setlist[myenuma]{label=\upshape(\alph*), ref=\alpha*}
  \usepackage{tocloft}
\usepackage{titlesec}
  \titleformat*{\section}{\large\bfseries}
  \titleformat*{\subsection}{\bfseries}
  \titleformat{\subsubsection}{\itshape}{\thesubsubsection}{0.5em}{}
\usepackage{titling}
\usepackage{authblk}
 
\title{\Large\textbf{\boldmath Scalar curvature rigidity for $\KO$-bands}}
\author{Thomas Tony
}
\date{\vspace{-2.5\baselineskip}}
\hypersetup{
  colorlinks=true,
  allcolors=blue,
  pdfauthor=Thomas Tony,
  pdftitle={Scalar curvature rigidity for KO-bands},
}
\newcommand*{\keywordbullet}{\,\textcolor{darkgray}{\scriptsize\textbullet\footnotesize\,}}
\providecommand{\keywords}[4]
{
  \footnotesize
  \textbf{\textit{Keywords---}} #1\keywordbullet #2\keywordbullet #3\keywordbullet #4
}
\AtEndDocument{\bigskip{\footnotesize%
  \textsc{Texas A\&M University, Department of Mathematics, 155 Ireland Street, College Station, TX 77843, USA} \par  
  email:~\href{mailto:math@ttony.eu}{math@ttony.eu}, url:~\href{https://www.ttony.eu}{www.ttony.eu}
}}
\definecolor{myCustomColor}{rgb}{0.0, 0.2, 0.4}

\begin{document}
\maketitle
\begin{abstract}
  We extend the band rigidity theorem of Cecchini and Zeidler to the full class of $\KO$-bands. This includes, in particular, overtorical spin bands and bands of the form $M\times\sqbrackets{-1,1}$, where~$M$ is a closed connected spin manifold with non-vanishing Rosenberg index. The proof relies on higher index theory for elliptic boundary value problems and the analysis of almost harmonic spinors. Moreover, we illustrate the significance of higher index theory in this context by constructing closed connected spin manifolds which are not $\widehat{A}$-area-enlargeable and whose non-zero Rosenberg index cannot be detected by families of finite-dimensional flat twists.
\end{abstract}
\keywords{Scalar curvature rigidity}{band width}{Dirac operator}{higher index theory}
\normalsize
%
\section{Introduction and main results} \label{sec:introduction}
Gromov's band width conjecture \cite[Section~11.12, Conjecture~C]{Gromov2018} states that if~$F$ is a closed connected manifold of dimension~$n-1\geq 5$ which does not admit a metric of positive scalar curvature, then every Riemannian metric~$g$ on~$V=F\times\sqbrackets{0,1}$ with $\scal_g\geq n\brackets{n-1}$ satisfies 
\begin{equation}
  \width\brackets{V,g}\leq \frac{2\pi}{n}, \tag{band width estimate}
\end{equation}
where the width of~$\brackets{V,g}$ is the distance between its two boundary components. The conjecture is known, in particular, for spin manifolds~$F$ with non-vanishing Rosenberg index \cite{Cecchini2020,Zeidler2020,Zeidler2022}. These include enlargeable spin manifolds as well as spin manifolds with non-vanishing $\widehat{A}$-genus or Hitchin invariant \cite{Hanke2007,Higson2000}. More generally, without assuming that~$V$ is a topological product, \textcite[Proposition~5.5]{Zeidler2020} established the band width estimate for all $\KO$-bands (\cref{def:KO-band}).\medbreak
Under additional lower bounds on the mean curvature of the boundary, one obtains a sharper upper bound on the width which can be attained. For spin bands~$V$ satisfying $\widehat{A}\brackets{\partial_-V}\neq 0$, \textcite[Theorem~9.1]{Cecchini2024} showed that equality in this refined estimate implies that~$\brackets{V,g}$ is isometric to a warped product. The assumption on the $\widehat{A}$-genus is rather restrictive, since it fails for many bands, including all bands of dimension~$n\not\equiv 1\pmod{4}$ as well as torical bands~$T^{n-1}\times\sqbrackets{-1,1}$. Related comparison and rigidity results were obtained by \textcite{Raede2023} using $\mu$-bubbles, by \textcite[Theorem~2.10]{Hirsch2025} in dimension three using spacetime harmonic functions and, more recently, by \textcite[Theorem~1.12]{ChaiSun2026} for torical bands using warped $\mu$-bubbles.\medbreak
In this article, we extend the band rigidity theorem by \textcite{Cecchini2024} to the full class of $\KO$-bands in arbitrary dimensions~$n\geq 2$ (\cref{MainThm}). This generalization is in the spirit of the higher index approach to scalar curvature rigidity pursued in \cite{TonyDissertation}. In particular, our result applies to all overtorical spin bands \cite[cf.][Proposition~5.2]{Zeidler2020} as well as to all bands of the form~$F\times\sqbrackets{0,1}$, where~$F$ is a closed connected spin manifold with non-vanishing Rosenberg index. In \cref{rem:examples-KO-bands,ex:K3-torus,thm:example}, we discuss further sufficient conditions and illustrate how the class of $\KO$-bands extends beyond more classical examples such as $\widehat{A}$-overtorical spin bands.\medbreak
\begin{predef}[{cf.~\cite[Section~5]{Zeidler2020}}] \label{def:KO-band}
  A \textit{spin band} is a compact connected spin manifold~$V$ together with a decomposition of its boundary into two non-empty unions of connected components~$\partial V=\partial_-V\sqcup\partial_+V$. For a Riemannian metric~$g$ on~$V$, we define the width~$\width\brackets{V,g}$ as the distance between the two boundary components. An $n$-dimensional spin band~$V$ is called
  \begin{itemize}
    \item \textit{$\widehat{A}$-overtorical} if, for some~$1\leq k\leq n$, it admits a smooth map~$f\colon V\to T^{k-1}\times\sqbrackets{-1,1}$ of non-zero $\widehat{A}$-degree satisfying~$f\brackets{\partial_\pm V}\subseteq T^{k-1}\times\set{\pm1}$. If one can choose~$k=n$, the band $V$ is called \textit{overtorical}.
    \item a \textit{$\KO$-band} if
    \begin{equation} \label{eq:index-hypothesis}
      \ind\brackets[\Big]{\Dirac_{\SpinBdl \partial_-V\otimes \restrict{\mathcal{L}\brackets{V}}{\partial_-V}}}\neq 0 \in \KO_{n-1}\brackets{\Cstar\pi_1\brackets{V}}.
    \end{equation}
  \end{itemize}
  Here, we consider the $\ComplexCl$-linear spin Dirac operator on~$\partial_-V$ twisted by the restriction of the Mishchenko--Fomenko bundle~$\mathcal{L}\brackets{V}$ of~$V$. Its index takes values in the Real $K$-theory of the maximal group $\Cstar$-algebra of the fundamental group of~$V$ \cite[cf.][Section~2]{Tony2025a}.
\end{predef}
%
%
\begin{prethm}[Band rigidity] \label{MainThm}
  Let~$V$ be a $\KO$-band of dimension $n\geq 2$ and let~$g$ be a Riemannian metric on~$V$. Suppose there exist~$t_-$ and~$t_+$ with $-\tfrac{\pi}{n}<t_-<t_+<\tfrac{\pi}{n}$ such that 
  \begin{equation}
    \scal_g\geq n\brackets{n-1}, \quad 
    \width \brackets{V,g}\geq t_+-t_- \quad \text{and} \quad
    \restrict{H_g}{\partial_{\pm}V}\geq \mp \tan\brackets{\tfrac{1}{2}nt_{\pm}}.
  \end{equation}
  Then
  \begin{equation}
    \brackets{V,g}\cong \brackets{\partial_- V\times \sqbrackets{t_-,t_+}, \phi^2g_0 + \mathd t^2} \quad \text{(isometric as bands)},
  \end{equation}
  where $\phi\brackets{t}=\cos\brackets{\frac{1}{2}nt}^{\slfrac{2}{n}}$ and~$g_0$ is a Riemannian metric on~$\partial_-V$ such that $\brackets{\partial_-V,g_0}$ carries a non-trivial parallel spinor on a finite Riemannian covering. In particular, the metric $g_0$ on~$\partial_-V$ is Ricci-flat. 
\end{prethm}
Here~$H_g$ denotes the normalized mean curvature of~$\partial V$ with respect to the inward-pointing unit normal vector field, with the convention that the boundary of the Euclidean unit ball has mean curvature~$1$.
\cref{MainThm} implies the strict band width estimate for $\KO$-bands in \cite[Proposition~5.5]{Zeidler2020}. In particular, we recover Gromov's band width conjecture for closed connected spin manifolds with non-vanishing Rosenberg index.\medbreak
The proof of \cref{MainThm} follows the strategy of \textcite[Theorem~9.1]{Cecchini2024}. The main difference is that we work with the $\ComplexCl_{n,1}$-linear spinor bundle twisted by the Mishchenko--Fomenko bundle of the band~$V$, taking into account the full algebraic structure of its fibers (see \cref{general-setup}). Consequently, the classical theory of elliptic boundary value problems by \textcite{Baer2012} no longer applies. Instead, we use the theory developed in \cite{Tony2026} to establish an index theorem for a suitable Callias-type operator equipped with a chiral boundary condition (see \cref{sec:index-theory} and in particular \cref{index-theorem}).\medbreak
A further difficulty is that the non-vanishing of the higher index guarantees the existence of a family of almost harmonic sections, but need not yield a non-trivial harmonic section. Using a Lichnerowicz-type formula, we construct from the almost harmonic sections a family of almost parallel sections with respect to a modified connection. The difficulty of working with almost parallel sections was already addressed in \cite{Tony2025a} using higher elliptic regularity and Moser iteration. However, since the potential of our Callias-type operator is only Lipschitz, higher elliptic regularity given in \cite[Theorem~4.11]{Tony2026} does not apply and therefore doesn't yield the smoothness of the sections required for the argument in \cite{Tony2025a}. Nevertheless, we obtain $\Hsp^1$-regularity and, motivated by an argument of \textcite{Schick2021}, use the Poincaré inequality to show that this suffices to deduce the rigidity statement (see \cref{sec:rigidity}).
\begin{figure}[!t]
  \centering
  \begin{tikzcd}[
    arrows={Rightarrow,line width=0.47pt},
    column sep=4.2em,
    row sep=2.3em,
    cells={nodes={inner xsep=0.35em,inner ysep=0.35em}}
  ]
    V\text{ overtorical}
      \arrow[r] \arrow[d]
    & V\text{ $\widehat{A}$-overtorical}
      \arrow[d]
    & \widehat{A}\brackets{\partial_-V}\neq 0
      \arrow[l] \arrow[d] \\
    \partial_-V\text{ enlargeable}
      \arrow[dr,rounded corners=3pt,to path={|- (\tikztotarget) \tikztonodes}]
    & \text{\textbf{$V$ is a $\KO$-band}}
      \arrow[d,shift right=0.85ex]
    & \alpha_{\mathrm{Hit}}\brackets{\partial_-V}\neq 0
      \arrow[l]
      \arrow[dl,rounded corners=3pt,to path={|- (\tikztotarget) \tikztonodes}] \\
    & \alpha\brackets{\partial_-V}\neq 0
      \arrow[u,shift right=0.85ex,"{\brackets{\ast}}"']
    &
  \end{tikzcd}
  \caption[Sufficient conditions for $\KO$-bands]{Sufficient conditions for a spin band~$V$ with connected negative boundary~$\partial_-V$ to be a $\KO$-band. Here~$\alpha$ and~$\alpha_{\mathrm{Hit}}$ denote the Rosenberg index and the Hitchin invariant, respectively. The implication~$\brackets{\ast}$ holds if the homomorphism $\pi_1\brackets{\partial_-V}\to\pi_1\brackets{V}$ induced by the inclusion admits a left inverse, in particular if~$V$ is diffeomorphic to~$\partial_-V\times\sqbrackets{0,1}$.}
  \label{fig:KO-bands}
\end{figure}
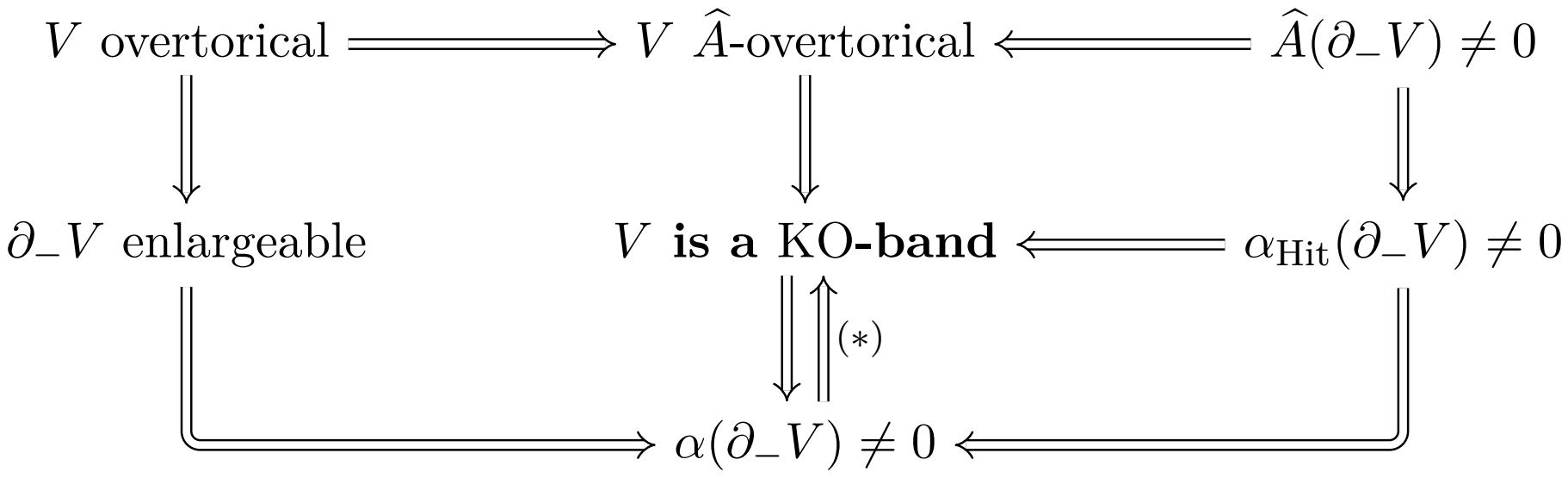
\begin{prerem}[Sufficient conditions for a spin band to be a $\KO$-band] \label{rem:examples-KO-bands}
  By the universal property of the maximal group $\Cstar$-algebra, \cref{def:KO-band} is equivalent to the original definition of a $\KO$-band by \textcite[Definition~4.3]{Zeidler2022} \cite[cf.][proof of Proposition~2.7]{Tony2025a}. A spin band~$V$ is a $\KO$-band if any of the following conditions is satisfied. See \cref{fig:KO-bands} for some of the implications when~$\partial_-V$ is connected. 
  \begin{enumerate}
    \item
      The Hitchin invariant of~$\partial_-V$ is non-zero \cite{Hitchin1974}. This includes the classical case of \mbox{$\widehat{A}\brackets{\partial_-V}\neq 0$} considered by \textcite[Theorem~9.1]{Cecchini2024}, as well as certain exotic spheres of dimension~$1$ or~$2$ modulo~$8$ \cite[cf.][Example~5.10]{Tony2025a}.
    \item 
      The manifold~$\partial_-V$ is connected, has non-zero Rosenberg index and the homomorphism
      \begin{equation}
        \pi_1\brackets{\partial_-V}\To{}\pi_1\brackets{V}
      \end{equation}
      induced by the inclusion admits a left inverse \cite[cf.][proof of Corollary~5.6]{Tony2025a}. The latter is satisfied, for instance, if~$V$ is a topological product band. Examples of manifolds with non-zero Rosenberg index include enlargeable and area-enlargeable spin manifolds, in particular closed spin manifolds admitting a metric of non-positive sectional curvature \cite{Hanke2006,Hanke2007}.
    \item
      There exists a smooth map $f\colon V\to F$ to a closed connected oriented $\brackets{n-1}$-dimensional manifold~$F$ such that
      \begin{equation}
        \deg\brackets[\big]{\restrict{f}{\partial_-V}}\neq 0,
      \end{equation}
      where~$F$ is enlargeable or area-enlargeable, or~$F$ is rationally essential and~$\pi_1\brackets{F}$ satisfies the strong Novikov conjecture. Indeed, arguing as in \cite[Remark~1.6 and Section~6]{Riedler2026}, the spin Dirac operator on~$\partial_-V$ twisted by the restriction of the flat bundle~$f^*\mathcal{L}\brackets{F}$ to~$\partial_-V$ has non-vanishing index. In particular, taking~$F=T^{n-1}$, we recover the class of overtorical spin bands.
    \item
      The band~$V$ is $\widehat{A}$-overtorical \cite[Proposition~5.2]{Zeidler2020}.
  \end{enumerate}
\end{prerem}
\begin{preex} \label{ex:K3-torus}
  Consider the spin band
  \begin{equation}
    V=K3\times T^k\times\sqbrackets{-1,1}
    \quad\text{for some}\quad k\geq 3.
  \end{equation}
  Since $\widehat{A}\brackets{K3}=2$, the projection $V\to T^k\times\sqbrackets{-1,1}$ has non-zero $\widehat{A}$-degree. Hence, $V$ is an $\widehat{A}$-overtorical spin band and therefore a $\KO$-band by \cite[Proposition~5.2]{Zeidler2020}. In particular, \cref{MainThm} applies to~$V$.
  On the other hand, $\widehat{A}\brackets{\partial_-V}=0$, the band~$V$ is of dimension at least eight and is not even overtorical, since
  \begin{equation}
    b_1\brackets{\partial_-V}=k<k+4=\dim\brackets{\partial_-V}.
  \end{equation}
  Thus, the rigidity results of \textcite{Cecchini2024,ChaiSun2026} do not apply to this example.
\end{preex}
The following theorem yields explicit examples of $\mathrm{KO}$-bands~$V$ for which even families of finite-dimensional flat twists fail to detect the non-vanishing of the Rosenberg index of~$\partial_-V$, illustrating the significance of working with the Mishchenko--Fomenko bundle in \cref{MainThm}.
\begin{prethm}\label{thm:example}
  For every integer~$n\geq 4$, there exist infinitely many pairwise homotopy inequivalent closed connected spin manifolds~$M$ of dimension~$n$ satisfying the following properties.
  \begin{enumerate}
    \item \label{thm:example-item1}
      The Rosenberg index of~$M$ does not vanish.
    \item \label{thm:example-item2}
      The manifold~$M$ is not $\widehat{A}$-area-enlargeable.
    \item \label{thm:example-item3}
      For any continuous family of finite-dimensional orthogonal or unitary representations of~$\pi_1\brackets{M}$ parametrized by a compact Hausdorff space, the associated family of twisted spin Dirac operators on~$M$ has vanishing index.
  \end{enumerate}
  In particular, $\alpha_{\mathrm{Hit}}\brackets{M}=0$ and $M\times\sqbrackets{0,1}$ is a $\KO$-band which is not $\widehat{A}$-overtorical.
\end{prethm}
Here, a closed oriented $n$-dimensional manifold~$M$ is called \textit{$\widehat{A}$-area-enlargeable} if there exist a Riemannian metric on~$M$ and an integer~$1\leq k\leq n$ such that for every~$\epsilon>0$ one can find a Riemannian covering~$\overline{M}\to M$ and a smooth $\epsilon$-area-contracting map $h\colon\overline{M}\to S^k$ of non-zero $\widehat{A}$-degree which is constant outside a compact set. We equip~$S^k$ with its standard metric.\medbreak
To prove \cref{thm:example}, we adapt the surgery construction of \textcite[Example~2.2]{Schick1998}, replacing the cyclic factor~$\mathbb{Z}/3\mathbb{Z}$ by a suitable finitely presented group~$G$. In \cref{prop:G-to-M}, we give two conditions on an element~$b\in G$. The first ensures that the Rosenberg index of~$M$ is non-zero, while the second implies that all the family indices in~(\ref{thm:example-item3}) vanish. For the related question of detecting rational $K$-homology classes by families of finite-dimensional unitary representations in the context of the strong Novikov conjecture, see \cite[Section~3]{Ramras2013}. We verify these two conditions for an infinite family of Baumslag--Solitar groups. However, there is considerable freedom in the choice of~$G$. In fact, any finitely presented group can occur as a direct factor of~$\pi_1\brackets{M}$ (see \cref{rem:flexibility-in-construction-of-M}). \medbreak
While \cref{MainThm} already goes beyond the rigidity results of \textcite{Cecchini2024} and \textcite{ChaiSun2026} for $\widehat{A}$-overtorical spin bands in general and even for overtorical spin bands in sufficiently high dimensions, the examples in \cref{thm:example} and the flexibility of their construction illustrate how much further the higher index approach extends.
\subsection*{Structure of the article}

In \cref{general-setup}, we introduce the geometric and analytic setup and outline the proof of \cref{MainThm}. In \cref{sec:index-theory}, we prove an index theorem for the Callias-type operator equipped with a chiral boundary condition and deduce the existence of a family of almost harmonic sections. In \cref{sec:rigidity}, we use this family to prove \cref{MainThm}. The final section is devoted to the proof of \cref{thm:example}.
\subsection*{AI Statement}
The main idea of the proof of the band rigidity theorem goes back to the early stages of the author's PhD and motivated the development of the theory of elliptic boundary value problems in \cite{Tony2026}. In working out the details of the proof, the author used publicly available LLMs to discuss mathematical arguments, explore alternative approaches and simplify parts of the proof. The construction of the examples in \cref{thm:example} was suggested by one of these models.
\subsection*{Acknowledgements}
  Funded by the European Union (ERC Starting Grant 101116001 – COMSCAL)\footnote{
    Views and opinions expressed are however those of the author(s) only and do not necessarily reflect those of the European Union or the European Research Council. Neither the European Union nor the granting authority can be held responsible for them.
    %
    %
  }.
\section{Geometric setup and outline of the proof} \label{general-setup}
\begin{setup} \label{setup}
  Let~$V$ be a spin band of dimension~$n\geq 2$ equipped with a Riemannian metric~$g$ satisfying 
  \begin{equation}
    \scal_g\geq n\brackets{n-1}, \qquad
    \width\brackets{V,g}\geq t_+-t_- \qquad \text{and} \qquad
    \restrict{H_g}{\partial_{\pm}V}\geq \mp \tan\brackets{\frac{1}{2}nt_{\pm}}
  \end{equation}
  for some $\slfrac{-\pi}{n}<t_-<t_+<\slfrac{\pi}{n}$. We denote by $s\colon \partial V\to \set{\pm 1}$ the sign function mapping $\partial_+V$ to~$1$ and $\partial_-V$ to~$-1$, let~$T$ be the inward-pointing unit normal vector field along~$\partial V$, and denote its dual covector field by~$\tau=T^\flat$. 
\end{setup}
Since $\width\brackets{V,g}\geq t_+-t_-$, there exists a $1$-Lipschitz map 
\begin{equation}
  x\colon V \To{} \sqbrackets{t_-,t_+}
\end{equation}
which is smooth near the boundary of~$V$ and satisfies $\partial_{\pm}V\subseteq x^{-1}\brackets{t_\pm}$ \cite[cf.][Lemma~7.2]{Cecchini2024}.\medbreak
We fix a spin structure on~$V$, that is, a principal $\Spin\brackets{n}$-bundle $\Spin\brackets{TV}$ lifting the principal $\SO\brackets{n}$-bundle of oriented orthonormal frames of~$TV$ along the double covering $\Spin\brackets{n}\to\SO\brackets{n}$. Denote by~$\ComplexCl_{p,q}$ the graded Real Clifford algebra on~$\R^p\oplus\R^q$ with respect to the relation $\brackets{x\oplus y}^2=\brackets{-\norm{x}^2+\norm{y}^2}1$ for~$x\oplus y\in\R^p\oplus\R^q$ \cite[cf.][Section~1.1]{Ebert2016}. Let
\begin{itemize}
  \item 
    $\SpinBdl V\coloneqq \Spin\brackets{TV}\times_{\Spin\brackets{n}} \ComplexCl_{n,0}$ be the $\ComplexCl_{n,0}$-linear spinor bundle of the spin manifold~$V$ equipped with its natural Real structure and natural grading (cf. \cite[Chapter~2~\S8]{Lawson1989} and \cite[][Section~2.2]{Tony2025a}),
  \item 
    $\underline{\ComplexCl_{0,1}}\to V$ be the trivial bundle of graded Real Hilbert $\ComplexCl_{0,1}$-modules~$\ComplexCl_{0,1}$ equipped with its canonical flat connection, and
  \item $\mathcal{L}\brackets{V}\coloneqq \widetilde{V} \times_{\pi_1\brackets{V}} \Cstar\pi_1\brackets{V}$ be the Mishchenko--Fomenko bundle of the manifold~$V$ equipped with its flat connection, natural Real structure and trivial grading (see \cite{Mishchenko1980} and \cite[Section~2.3]{Tony2025a}). 
\end{itemize} 
\medbreak
Denote by~$\A$ the graded Real $\Cstar$-algebra $\ComplexCl_{n,1}\tensgr\,\Cstar\pi_1\brackets{V}$. We obtain a graded Real $\A$-linear Dirac bundle \cite[cf.][Section~2.2, in particular Construction~2.2]{Tony2025a}
\begin{equation}
  \SpinBdl\coloneqq \SpinBdl V \tensgr \underline{\ComplexCl_{0,1}} \tensgr \mathcal{L}\brackets{V}\To{} V 
\end{equation}
with induced $\A$-linear Dirac operator~$\Dirac$. The bundle~$\SpinBdl$ is equipped with Clifford multiplications
\begin{equation}
  c\colon T^*V \To{} \End_{\A} \brackets{\SpinBdl} 
  \quad \text{and} \quad 
  \overline{c} \colon \underline{\R} \To{} \End_{\A}\brackets{\SpinBdl}
\end{equation}
induced by left multiplication of $\R^n\cong \R^n\oplus \set{0}\subseteq \ComplexCl_{n,1}$ and $\R^1\cong \set{0}\oplus \R^1\subseteq \ComplexCl_{n,1}$ on $\ComplexCl_{n,1}$, respectively. Thus, the Clifford multiplications~$c$ and~$\overline{c}$ anticommute and are both parallel, Real and odd. Moreover,
\begin{itemize}
  \item $c\brackets{\xi}$ is skew-adjoint and $c\brackets{\xi}^2=-\norm{\xi}^2_g$ for all $\xi\in T^*V$, and
  \item $\overline{c}\brackets{\textbf{1}}$ is self-adjoint and $\overline{c}\brackets{\textbf{1}}^2=1$.
\end{itemize}
Here~$\mathbf{1}\in \Cinfty\brackets{V,\underline{\R}}$ denotes the constant one section of the bundle $\underline{\R}\to V$.\medbreak
The bundle~$\SpinBdl$ is equipped with a fiberwise $\A$-valued inner product induced by the $\A$-valued inner product on~$\A$ given by $\scalarproduct{a}{b}=a^*b$ for $a,b\in\A$. For every $u,v\in\Cinfty\brackets{V,\SpinBdl}$ and $p\in V$, we denote the corresponding inner product of~$u$ and~$v$ at~$p$ by $\scalarproduct{u}{v}_p\in\A$ and write
\begin{equation}
  \abs{u}_p^2\coloneqq \scalarproduct{u}{u}_p\in\A
  \quad \text{and} \quad
  \norm{u}_p^2\coloneqq \Anorm{\scalarproduct{u}{u}_p}\in\R.
\end{equation}
The $\A$-valued $\Ltwo$-inner product on $\Cinfty\brackets{V,\SpinBdl}$ is defined via
\begin{equation}
  \Ltwoscalarproduct{u}{v}\coloneqq \int_V \scalarproduct{u}{v}_p\intmathd p\in\A,
\end{equation}
where the integration is with respect to the Riemannian volume measure of~$V$. Analogously, we write
\begin{equation}
  \Ltwoabs{u}^2\coloneqq \Ltwoscalarproduct{u}{u}\in\A
  \quad \text{and} \quad
  \Ltwonorm{u}^2\coloneqq \Anorm{\Ltwoscalarproduct{u}{u}}\in\R.
\end{equation}\medbreak
We now define the Callias-type operator~$\CalOp_\psi$ and the boundary involution~$\chi$ which play a central role in the proof of \cref{MainThm}.
\begin{itemize}
  \item
    For every Lipschitz potential $\psi\colon V\to\R$ we define the Callias-type operator
    \begin{equation}
      \CalOp_\psi\coloneqq \Dirac+\psi\,\overline{c}\brackets{\textbf{1}}
      \colon \Cinfty\brackets{V,\SpinBdl}\To{}\Ltwo\brackets{V,\SpinBdl}.
    \end{equation}
  \item
    Along the boundary of~$V$ we define the even Real self-adjoint involution
    \begin{equation}
      \chi\coloneqq sc\brackets{\tau}\overline{c}\brackets{\textbf{1}}
      \in\End_{\A}\brackets[\big]{\restrict{\SpinBdl}{\partial V}}
    \end{equation}
    and set~$\Cinfty\brackets{V,\SpinBdl;B_\chi} \coloneqq\set{u\in\Cinfty\brackets{V,\SpinBdl}\mid \chi\restrict{u}{\partial V}=\restrict{u}{\partial V}}$.
\end{itemize}\medbreak
For a suitable choice of the potential~$\psi$, the Callias-type operator~$\CalOp_\psi$ satisfies the estimate stated in \cref{prop:Lichnerowicz} for all smooth sections satisfying the boundary condition~$B_\chi$. This estimate follows from the Lichnerowicz formula for twisted Dirac operators, the Penrose--Friedrich identity and Green's formula \cite[see][Sections~2 and~4]{Cecchini2024}. Note that the Clifford multiplication~$\overline{c}\brackets{\textbf{1}}$ plays the role of the involution~$\sigma$ in \cite{Cecchini2024}.
\begin{prop}[Lichnerowicz-type formula] \label{prop:Lichnerowicz}
  The Callias-type operator $\CalOp_\psi$ with respect to the Lipschitz potential $\psi \coloneqq \frac{n}{2}\tan\brackets{\frac{nx}{2}}$ satisfies
  \begin{equation} \label{eq:Lichnerowicz-type}
    \begin{split}
      \abs[\big]{\CalOp_\psi u}_{\Ltwo}^2\geq
      \tfrac{n}{n-1}\abs[\big]{\mathcal{P}u}_{\Ltwo}^2+\Ltwoscalarproduct[\big]{\tfrac{n^2}{4}\brackets[\big]{1+\tan^2\brackets[\big]{\tfrac{n}{2}x}}\brackets[\big]{\underbrace{1+c\brackets{\mathd x}\overline{c}\brackets{\textbf{1}}}_{\geq\,1-\norm{\mathd x}\,\geq \,0}}u}{u}
    \end{split}
  \end{equation}
  for all smooth sections $u\in \Cinfty\brackets{V,\SpinBdl; B_\chi}$. Here the Penrose operator~$\mathcal{P}$ is defined via
  \begin{equation}
    \mathcal{P}\colon \Cinfty\brackets{V,\SpinBdl}\to \Cinfty\brackets{V,T^*V\otimes \SpinBdl}, \quad 
    \mathcal{P}_X\coloneqq \nabla_X+\tfrac{1}{n}c\brackets{X^\flat}\Dirac \quad \text{for} \quad X\in TV.
  \end{equation} 
\end{prop}
\begin{proof}
  Let $u\in\Cinfty\brackets{V,\SpinBdl;B_\chi}$. We use the following identities, as in the proof of \cite[Theorem~4.3]{Cecchini2024}.
  \begin{align}
  &\Dirac^2=\nabla^*\nabla+\tfrac{1}{4}\scal_g,
  \tag{Lichnerowicz formula}\\
  &\Ltwoabs{\nabla u}^2=\Ltwoabs{\mathcal{P}u}^2+\tfrac{1}{n}\Ltwoabs{\Dirac u}^2,
  \tag{Penrose--Friedrich identity}\\
  &\Ltwoscalarproduct{\Dirac v}{u}-\Ltwoscalarproduct{v}{\Dirac u}
  =-\int_{\partial V}\scalarproduct[\big]{c\brackets{\tau}\restrict{v}{\partial V}}{\restrict{u}{\partial V}}_p\intmathd p,
  \tag{Green's formula}\\
  &\Ltwoscalarproduct{\nabla^*\nabla u}{u}
  =\Ltwoabs{\nabla u}^2+\int_{\partial V}\scalarproduct[\big]{\restrict{\nabla_Tu}{\partial V}}{\restrict{u}{\partial V}}_p\intmathd p, \text{ and}
  \tag{Integration by parts}\\
  &\scalarproduct[\big]{\brackets{c\brackets{\tau}\Dirac+\nabla_T}u}{u}_q=\tfrac{n-1}{2}H_g\abs{u}^2_q.
  \tag{Boundary identity}
\end{align}
These identities hold for all $q\in \partial V$ and all $v\in\Cinfty\brackets{V,\SpinBdl}$. Here we used that both $\underline{\ComplexCl_{0,1}}$ and $\mathcal{L}\brackets{V}$ are equipped with flat connections, and that the identities used by \textcite{Cecchini2024} carry over to the $\A$-valued inner product. Applying Green's formula, the Lichnerowicz formula, integration by parts and the Penrose--Friedrich identity, we obtain
\begin{equation} \label{eq:proof-Lichnerowicz-type-formula1}
    \Ltwoabs{\Dirac u}^2
    =\Ltwoabs{\mathcal{P}u}^2+\tfrac{1}{n}\Ltwoabs{\Dirac u}^2
    +\Ltwoscalarproduct{\tfrac{1}{4}\scal_g u}{u}
    +\int_{\partial V}\scalarproduct[\big]{
    \restrict{\brackets{c\brackets{\tau}\Dirac+\nabla_T}u}{\partial V}}
    {\restrict{u}{\partial V}}_p\intmathd p.
\end{equation}
Since~$\psi$ is Lipschitz, Green's formula applies to~$v=\psi\,\overline{c}\brackets{\textbf{1}}u$ by approximation in~$\Hsp^1$. Rearranging \cref{eq:proof-Lichnerowicz-type-formula1} and expanding $\Ltwoabs{\CalOp_\psi u}^2$, we obtain by Green's formula, the boundary identity and $\chi\restrict{u}{\partial V}=\restrict{u}{\partial V}$
  \begin{equation}
      \Ltwoabs{\CalOp_\psi u}^2
      =\tfrac{n}{n-1}\Ltwoabs{\mathcal{P}u}^2
      +\Ltwoscalarproduct[\big]{\brackets[\big]{
      \tfrac{n}{4\brackets{n-1}}\scal_g+\psi^2
      +c\brackets{\mathd\psi}\overline{c}\brackets{\textbf{1}}}u}{u}
      +\int_{\partial V}
      \brackets{\tfrac{n}{2}H_g+s\psi}\abs{u}_p^2\intmathd p.
  \end{equation}
  By \cref{setup}, the boundary term is non-negative and $\scal_g\geq n\brackets{n-1}$. Together with
  \begin{equation}
    \mathd\psi=\tfrac{n^2}{4}\brackets[\big]{1+\tan^2\brackets{\tfrac{n}{2}x}}\mathd x,
  \end{equation}
  which holds almost everywhere, we obtain \cref{eq:Lichnerowicz-type}. Finally, since $c\brackets{\mathd x}\overline{c}\brackets{\textbf{1}}$ is self-adjoint and its square is equal to $\norm{\mathd x}^2$, its pointwise operator norm is equal to $\norm{\mathd x}$. Hence, using that~$x$ is $1$-Lipschitz, we obtain
  \begin{equation} \label{eq:clifford-multiplication-lower-bound}
    c\brackets{\mathd x}\overline{c}\brackets{\textbf{1}}
    \geq -\norm{\mathd x}\geq -1
  \end{equation}
  almost everywhere, and the proposition is proved.
\end{proof}
The following rigidity lemma is due to \textcite[proof of Theorem~8.3]{Cecchini2024}. For completeness, we give a brief proof below.
\begin{lem}[Rigidity] \label{lem:rigidity}
  If the Lipschitz map~$x$ is smooth and satisfies
  \begin{equation}
    \norm{\mathd x}=1 \quad \text{and} \quad
    \nabla^2 x=-\tfrac{2\psi}{n}\brackets{g-\mathd x\otimes \mathd x},
  \end{equation}
  then
  \begin{equation}
    \brackets{V,g}\cong \brackets{\partial_- V\times \sqbrackets{t_-,t_+}, \phi^2g_0 + \mathd t^2} \quad \text{(isometric as bands)},
  \end{equation}
  where $\phi\brackets{t}\coloneqq \cos\brackets{\frac{1}{2}nt}^{\slfrac{2}{n}}$ and~$g_0\coloneqq \phi\brackets{t_-}^{-2}\restrict{g}{\partial_- V}$.
\end{lem}
\begin{proof}
  Since~$\mathd x\brackets{\nabla x}=1$, the function~$x$ increases at unit speed along the integral curves of~$\nabla x$. By compactness of~$V$ and the boundary values of~$x$, the integral curve through an interior point~$p$ meets~$\partial_\pm V$ at time~$t_\pm-x\brackets{p}$. Hence, the flow~$\Phi$ of the gradient of~$x$ induces a diffeomorphism of bands
  \begin{equation}
    F\colon \partial_-V\times\sqbrackets{t_-,t_+}\To{}V,
    \quad \brackets{p,t}\mapsto\Phi_{t-t_-}\brackets{p}
  \end{equation}
  satisfying $x\brackets{F\brackets{p,t}}=t$. Moreover, $F^*g=g_t+\mathd t^2$ for a smooth family of Riemannian metrics~$g_t$ on~$\partial_-V$. The assumption on the Hessian of~$x$ implies that~$g_t$ satisfies the differential equation
  \begin{equation}
    \tfrac{\mathd}{\mathd t}g_t=-2\tan\brackets{\tfrac{n}{2}t}g_t
    \quad \text{with initial value} \quad
    g_{t_-}=\restrict{g}{\partial_-V}.
  \end{equation}
  Since $\phi\brackets{t}^2g_0$ satisfies the same differential equation with the same initial value, the lemma follows by uniqueness.
\end{proof}
We briefly recall the proof of band rigidity under the stronger assumption $\widehat{A}\brackets{\partial_-V}\neq 0$. In this case, \textcite[Theorem~9.1]{Cecchini2024} use the index theory for elliptic boundary value problems by \textcite{Baer2012} to obtain a non-trivial $\CalOp_\psi$-harmonic section~$u$ satisfying $\chi\restrict{u}{\partial V}=\restrict{u}{\partial V}$ without twisting by the Mishchenko--Fomenko bundle. By the Lichnerowicz-type formula in \cref{prop:Lichnerowicz}, they obtain
\begin{equation} \label{eq:classical-proof}
  \mathcal{P}u=0
  \quad \text{and} \quad
  c\brackets{\mathd x}\overline{c}\brackets{\textbf{1}}u=-u
\end{equation}
almost everywhere. Using the Clifford relation in \cref{eq:classical-proof} and the particular choice of the potential~$\psi$, they deduce by interior elliptic regularity that~$u$ is smooth in the interior of~$V$. Moreover, \cref{eq:classical-proof} implies that the section $w\coloneqq\phi\brackets{x}^{-1/2}u$ is parallel with respect to the modified metric connection~$\widehat{\nabla}=\nabla+\omega$, with~$\omega$ as in \cref{lem:existence-ve}. Consequently, $\abs{w}$ is a positive constant, hence~$u$ is nowhere vanishing. Together with the Clifford relation in \cref{eq:classical-proof}, this implies that~$x$ is smooth and satisfies $\norm{\mathd x}=1$. Finally, differentiating the Clifford relation for~$w$ and using $\widehat{\nabla}w=0$, they obtain
\begin{equation}
  \nabla^2 x=-\tfrac{2\psi}{n}\brackets{g-\mathd x\otimes\mathd x},
\end{equation}
and the rigidity statement follows from \cref{lem:rigidity}.\medbreak
After twisting by the Mishchenko--Fomenko bundle~$\mathcal{L}\brackets{V}$, the classical theory of elliptic boundary value problems by \textcite{Baer2012} no longer applies. In \cref{sec:index-theory}, we use the boundary value problem theory for bundles of Hilbert $\Cstar$-modules developed in \cite{Tony2026} to show that under the index hypothesis of \cref{MainThm} the higher index of the Callias-type operator~$\CalOp_\psi$ equipped with the boundary condition~$B_\chi$ does not vanish (see \cref{index-theorem}). Instead of a non-trivial harmonic section, we obtain by the functional calculus a family of $\Ltwo$-normalized almost harmonic sections~$\ue$ (see \cref{cor:existence_ue}).\medbreak
In \cref{sec:rigidity}, we show that such a family suffices to deduce the rigidity statement. Using \cref{prop:Lichnerowicz}, we obtain a family of almost parallel sections~$\ve$ satisfying the Clifford relation in \cref{eq:classical-proof} approximately in~$\Ltwo$ (see \cref{lem:existence-ve}). While the classical regularity argument no longer applies to the sections~$\ue$, we show in \cref{lem:ve-almost constant,lem:dx-lipschitz-1-and-hessian-identity} that $\norm{\mathd x}=1$ almost everywhere and that~$x$ satisfies the desired Hessian equation in the weak sense. A bootstrapping argument then yields the smoothness of~$x$, and the rigidity statement follows from \cref{lem:rigidity}.
\section{An index theorem for the Callias-type operator} \label{sec:index-theory}
In this section, we establish an index theorem for the Callias-type operator~$\CalOp_\psi$ equipped with the chiral boundary condition induced by~$\chi$ (\cref{index-theorem}). The resulting index formula is a higher index analogue of \cite[Corollary~3.10]{Cecchini2024} (see also \cite[Theorem~B]{Freed1998}). Under the index hypothesis in \cref{MainThm}, we then deduce the existence of a family of almost harmonic sections (\cref{cor:existence_ue}).\medbreak
Let~$\SpinBdl_1\subseteq\restrict{\SpinBdl}{\partial V}$ denote the eigenbundle of~$\chi$ corresponding to the eigenvalue~$1$. Following \cite[Proposition~6.5]{Tony2026}, we define the chiral boundary condition
\begin{equation}
  B_\chi\coloneqq\Hsp^{1/2}\brackets{\partial V,\SpinBdl_1}
\end{equation}
and denote by
\begin{equation}
  \Hsp^1\brackets{V,\SpinBdl;B_\chi}
  \coloneqq\overline{\Cinfty\brackets{V,\SpinBdl;B_\chi}}^{\norm{\placeholder}_{\Hsp^1}}
\end{equation}
the closure of $\Cinfty\brackets{V,\SpinBdl;B_\chi}$ with respect to the $\Hsp^1$-norm.
We equip~$\partial_-V$ with the spin structure and orientation induced by the ordered splitting $\restrict{TV}{\partial_-V}=T\partial_-V\oplus\R T$, where~$T$ is the inward-pointing unit normal vector field.
\begin{thm} \label{index-theorem}
  Let~$\psi\colon V\to\R$ be a Lipschitz potential. Then the closure of the unbounded operator $\CalOp_\psi \colon \Cinfty\brackets{V,\SpinBdl; B_\chi}\to \Ltwo\brackets{V,\SpinBdl}$, denoted by 
  \begin{equation}
    \CalOp_\psi^\chi\colon \dom\brackets{\CalOp^\chi_\psi} \To{} \Ltwo\brackets{V,\SpinBdl},
  \end{equation}
  is an odd Real self-adjoint and regular Fredholm operator with domain equal to $\Hsp^1\brackets{V,\SpinBdl; B_\chi}$ and index given by
  \begin{equation} \label{eq:index-theorem}
    \ind\brackets[\big]{\CalOp^\chi_\psi}
    =\ind\brackets[\Big]{\Dirac_{\SpinBdl \partial_-V\otimes \restrict{\mathcal{L}\brackets{V}}{\partial_-V}}} \in  \KO_{n-1}\brackets{\Cstar\pi_1\brackets{V}}.
  \end{equation}
\end{thm}
\begin{proof}
  We first consider the case $\psi=0$. Since the principal symbol of~$\Dirac$ is given by $\sigma_\Dirac\brackets{\xi}=c\brackets{\xi}$ for every $\xi\in T^*V$, the operator~$\Dirac$ is boundary symmetric with respect to~$T$ in the sense of \cite[Definition~3.2]{Tony2026}. Moreover, the boundary involution~$\chi$ anticommutes with~$c\brackets{\tau}$ and commutes with~$c\brackets{\xi}$ for every $\xi\in\restrict{T^*V}{\partial V}$ with $\xi\brackets{T}=0$. Hence, by \cite[Proposition~6.5]{Tony2026}, the boundary condition~$B_\chi$ is right-elliptic, complementable and self-adjoint. Since~$\chi$ is even and Real, the boundary condition~$B_\chi$ is invariant under the grading automorphism and the Real structure of~$\SpinBdl$. It follows by \cite[Corollaries~4.9 and~4.10 and Theorem~5.5]{Tony2026} that the closure of $\Dirac\colon \Cinfty\brackets{V,\SpinBdl;B_\chi}\to \Ltwo\brackets{V,\SpinBdl}$,
  \begin{equation}
    \CalOp_0^\chi\colon \Hsp^1\brackets{V,\SpinBdl;B_\chi}
    \To{} \Ltwo\brackets{V,\SpinBdl},
  \end{equation}
  is an odd Real self-adjoint and regular Fredholm operator.\medbreak
  Let now $\psi\colon V\to\R$ be an arbitrary Lipschitz potential. Since multiplication by $\psi\,\overline{c}\brackets{\textbf{1}}$ defines a bounded odd Real self-adjoint operator on $\Ltwo\brackets{V,\SpinBdl}$, we obtain
  \begin{equation}
    \CalOp_\psi^\chi=\CalOp_0^\chi+\psi\,\overline{c}\brackets{\textbf{1}}
    \quad\text{and}\quad
    \dom\brackets{\CalOp_\psi^\chi}
    =\dom\brackets{\CalOp_0^\chi}
    =\Hsp^1\brackets{V,\SpinBdl;B_\chi}.
  \end{equation}
  In particular, $\CalOp_\psi^\chi$ is odd, Real, self-adjoint and regular. Since~$V$ is compact, $\CalOp_0^\chi$ has compact resolvent by the elliptic estimate and Rellich's theorem \cite[cf.][Theorem~4.6, Proposition~2.11~(2) and the proof of Theorem~5.5]{Tony2026}. Hence, by the resolvent identity, $\CalOp_{t\psi}^\chi$ has compact resolvent and hence is Fredholm for every~$t\in\sqbrackets{0,1}$. Since the perturbation is bounded, all graph norms on the common domain are equivalent. With this domain equipped with the graph norm of~$\CalOp_0^\chi$, the operators~$\CalOp_{t\psi}^\chi$ vary continuously in operator norm as bounded maps from this domain to~$\Ltwo\brackets{V,\SpinBdl}$. Applying \cite[Lemma~2.8]{Tony2026} with~$K_t=\id$, we obtain
  \begin{equation} \label{eq:index-independence-potential}
    \ind\brackets{\CalOp_\psi^\chi}
    =\ind\brackets{\CalOp_0^\chi}.
  \end{equation}
  \medbreak
  It remains to prove the index formula in \cref{eq:index-theorem}. We attach the cylinders
  \begin{equation}
    Z_-\coloneqq\partial_-V\times(-\infty,-2]
    \quad\text{and}\quad
    Z_+\coloneqq\partial_+V\times[2,\infty)
  \end{equation}
  to~$V$ along~$\partial_-V$ and~$\partial_+V$, respectively, and denote the resulting spin manifold without boundary by~$W$. We extend~$g$ smoothly to a complete metric on~$W$ of the form~$\mathd t^2+g_t$ on~$Z\coloneqq Z_-\sqcup Z_+$ and extend~$\mathcal{L}\brackets{V}$ over~$Z$ by pulling back its restriction to~$\partial V$. We choose a smooth analogue~$\widehat{x}\colon W\to\R$ of the width function~$x$ satisfying
  \begin{equation}
    \widehat{x}\brackets{p,t}=t \quad\text{on}~Z
    \qquad\text{and}\qquad
    \abs{\widehat{x}}<2 \quad\text{in the interior of}~V.
  \end{equation}
  Then~$\widehat{x}$ is proper with bounded gradient and~$\widehat{x}^{-1}\brackets{-2}=\partial_-V$ is a regular level set with~$\nabla\widehat{x}=T$.\medbreak
  Denote by~$\Dirac_W$ the extended $\A$-linear Dirac operator. The Callias-type operator~$\CalOp_{\hat{x}}\coloneqq\Dirac_W+\widehat{x}\,\overline{c}\brackets{\textbf{1}}$ is invertible at infinity since
  \begin{equation}
    \CalOp_{\hat{x}}^2=\Dirac_W^2+\widehat{x}^2+c\brackets{\mathd\widehat{x}}\overline{c}\brackets{\textbf{1}}. 
  \end{equation}
  Cutting~$W$ along~$\partial V$ and using that~$c\brackets{\tau}B_\chi=B_{-\chi}$, we obtain by the splitting theorem \cite[Theorem~5.7 and Proposition~6.5]{Tony2026}
  \begin{equation}
    \ind\brackets{\CalOp_{\hat{x}}}
    =\ind\brackets{\CalOp_{\restrict{\hat{x}}{V}}^\chi}
    +\ind\brackets{\CalOp_Z^{-\chi}},
  \end{equation}
  where~$\CalOp_Z^{-\chi}$ denotes the restriction of~$\CalOp_{\hat{x}}$ to~$Z$ equipped with the boundary condition~$B_{-\chi}$.\medbreak
  Since~$\tau=-s\mathd t$ along~$\partial V$, we have~$-\chi=c\brackets{\mathd t}\overline{c}\brackets{\textbf{1}}$. Thus, every~$u\in\Cinfty_c\brackets{Z,\SpinBdl;B_{-\chi}}$ satisfies~$c\brackets{\mathd t}\overline{c}\brackets{\textbf{1}}u=u$ along~$\partial Z$. Using that~$s\mathd t$ is the inward-pointing unit conormal of~$Z$ and~$s\widehat{x}=2$ along~$\partial Z$, we obtain by Green's formula
  \begin{equation}
    \begin{split}
      \Ltwoabs{\CalOp_Z^{-\chi}u}^2
      &=\Ltwoabs{\Dirac_W u}^2
      +\Ltwoscalarproduct[\big]{\brackets{\widehat{x}^2+c\brackets{\mathd t}\overline{c}\brackets{\textbf{1}}}u}{u}
      +2\int_{\partial Z}\abs{u}_p^2\intmathd p\\
      &\geq 3\Ltwoabs{u}^2,
    \end{split}
  \end{equation}
  where we used that~$\abs{\widehat{x}}\geq 2$ on~$Z$ and that~$c\brackets{\mathd t}\overline{c}\brackets{\textbf{1}}$ is a self-adjoint involution. By \cite[Corollary~4.9]{Tony2026}, this estimate extends to~$\dom\brackets{\CalOp_Z^{-\chi}}$. Hence, the self-adjoint and regular operator~$\CalOp_Z^{-\chi}$ is invertible and has vanishing index.\medbreak
  Finally, since~$\nabla\widehat{x}=T$ along~$\partial_-V$, the spin structure and orientation induced on the level set agree with our convention. Using \cref{eq:index-independence-potential} and applying \cite[Theorem~A.1~(ii)]{Zeidler2022} to the regular value~$-2$, we obtain
  \begin{equation}
    \ind\brackets{\CalOp_\psi^\chi}
    =\ind\brackets{\CalOp_{\restrict{\hat{x}}{V}}^\chi}
    =\ind\brackets{\CalOp_{\hat{x}}}
    =\ind\brackets[\Big]{\Dirac_{\SpinBdl \partial_-V\otimes \restrict{\mathcal{L}\brackets{V}}{\partial_-V}}},
  \end{equation}
  and the theorem is proved.
\end{proof}
\begin{cor} \label{cor:existence_ue}
  Suppose~$V$ is a $\KO$-band and let~$\psi\colon V\to\R$ be a Lipschitz potential. Then there exists a family $\set{\ue}_{\epsilon>0}\subset \Hsp^1\brackets{V,\SpinBdl;B_\chi}$ such that $\Ltwonorm{\ue}=1$ and $\Ltwonorm{\CalOp_\psi^\chi \ue}<\epsilon$ for all $\epsilon>0$.
\end{cor}
\begin{proof}
  The proof is similar to that of \cite[Lemma~3.2]{Tony2025a}. By \cref{eq:index-theorem}, the self-adjoint and regular Fredholm operator~$\CalOp_\psi^\chi$ has non-zero index, hence $0\in\spec\brackets{\CalOp_\psi^\chi}$. Let
  \begin{equation}
    \Cz\brackets{\R} \To{} \Lin_\A\brackets{\Ltwo\brackets{V,\SpinBdl}}, \quad f\Mapsto f\brackets{\CalOp_\psi^\chi},
  \end{equation}
  be the functional calculus of $\CalOp_\psi^\chi$ \cite[cf.][Theorem~1.19]{Ebert2016}. \medbreak
  Fix some~$\epsilon>0$ and choose a smooth function~$f_\epsilon\colon \R\to\sqbrackets{0,2}$ satisfying $f_\epsilon\brackets{0}=2$ and $\supp\brackets{f_\epsilon}\subset\brackets{-\slfrac{\epsilon}{2},\slfrac{\epsilon}{2}}$. Since $0\in\spec\brackets{\CalOp_\psi^\chi}$ and $f_\epsilon\brackets{0}=2$, we have $\opnorm{f_\epsilon\brackets{\CalOp_\psi^\chi}}=2$. Hence, there exists~$\widehat{u}_\epsilon\in\Ltwo\brackets{V,\SpinBdl}$ such that $\Ltwonorm{\widehat{u}_\epsilon}=1$ and $\Ltwonorm{f_\epsilon\brackets{\CalOp_\psi^\chi}\widehat{u}_\epsilon}\geq 1$. We define
  \begin{equation}
    \ue\coloneqq f_\epsilon\brackets{\CalOp_\psi^\chi}\widehat{u}_\epsilon \, \Ltwonorm{f_\epsilon\brackets{\CalOp_\psi^\chi}\widehat{u}_\epsilon}^{-1} \in \dom\brackets{\CalOp_\psi^\chi}=\Hsp^1\brackets{V,\SpinBdl;B_\chi},
  \end{equation}
  where we used that the function~$t\mapsto tf_\epsilon\brackets{t}$ is bounded \cite[cf.][Proposition~2.5~(7)--(8)]{Tony2026}. Then~$\Ltwonorm{\ue}=1$ and the functional calculus yields
  \begin{equation}
    \Ltwonorm{\CalOp_\psi^\chi\ue}
    \leq\opnorm{\CalOp_\psi^\chi f_\epsilon\brackets{\CalOp_\psi^\chi}}
    \leq\sup_{t\in\R}\abs{tf_\epsilon\brackets{t}}<\epsilon.\qedhere
  \end{equation}
\end{proof}
\section{Almost parallel spinors and the rigidity} \label{sec:rigidity}
Throughout this section, we take~$\psi=\frac{n}{2}\tan\brackets{\frac{n}{2}x}$ as in \cref{prop:Lichnerowicz}. We prove \cref{MainThm} using the family of almost harmonic sections~$\ue$ obtained in \cref{cor:existence_ue}. We first use the Lichnerowicz-type formula in \cref{prop:Lichnerowicz} to construct a family of almost parallel sections~$\ve$ satisfying the Clifford relation in \cref{eq:classical-proof} approximately in~$\Ltwo$ (see \cref{lem:existence-ve}). Using the Poincaré inequality, we show in \cref{lem:ve-almost constant} that, after applying suitable states of the $\Cstar$-algebra~$\A$, the squared norms of~$\ve$ converge in~$\Lsp^1$ to a constant. This allows us to deduce in \cref{lem:dx-lipschitz-1-and-hessian-identity} that $\norm{\mathd x}=1$ almost everywhere and that~$x$ satisfies the desired Hessian equation in the weak sense.
\begin{lem} \label{lem:existence-ve}
  Suppose there exists a family~$\set{\ue}_{\epsilon>0}$ as in \cref{cor:existence_ue}, and let~$\omega$ be the $\Linfty$-one-form with values in the skew-adjoint $\A$-linear endomorphisms of~$\SpinBdl$ defined via
  \begin{equation}
    \omega\brackets{X}
    \coloneqq -\tfrac{\psi}{n}c\brackets{X^\flat\wedge \mathd x}
    \coloneqq -\tfrac{\psi}{2n}\brackets{c\brackets{X^\flat}c\brackets{\mathd x}-c\brackets{\mathd x}c\brackets{X^\flat}} 
    \quad \text{for} \quad X\in TV.
  \end{equation}
  Then there exists a family $\set{\ve}_{\epsilon>0}\subset \Hsp^1\brackets{V,\SpinBdl;B_\chi}$ together with a constant~$C$ such that
  \begin{equation} \label{eq:properties-ve}
    \Ltwonorm{\ve}=1, \qquad
    \Ltwonorm{\brackets{1+c\brackets{\mathd x}\overline{c}\brackets{\textbf{1}}}\ve}<C\, \epsilon, \text{ and} \qquad
    \Ltwonorm{\brackets{\nabla+\omega} \ve}<C\, \epsilon
  \end{equation}
  for all $\epsilon>0$.
\end{lem}
\begin{proof}
  Let~$\set{\ue}_{\epsilon>0}$ be a family as in \cref{cor:existence_ue}. By density, the estimate in \cref{eq:Lichnerowicz-type} extends to~$\Hsp^1\brackets{V,\SpinBdl;B_\chi}$ with~$\CalOp_\psi^\chi$ in place of~$\CalOp_\psi$. For each~$\epsilon>0$, define
  \begin{equation}
    w_\epsilon \coloneqq \phi\brackets{x}^{-1/2}\ue
    \in \Hsp^{1}\brackets{V,\SpinBdl;B_\chi},
    \qquad
    \phi\brackets{t} \coloneqq \cos\brackets[\big]{\tfrac{n}{2}t}^{2/n},
    \quad t\in\sqbrackets{t_-,t_+}.
  \end{equation}
  Multiplication by the Lipschitz function~$\phi\brackets{x}^{-1/2}$ is bounded on~$\Hsp^1$ and preserves the boundary condition. Since $0<\phi\brackets{x}\leq 1$ and $\Ltwonorm{\ue}=1$, we have $\Ltwonorm{w_\epsilon}\geq 1$ for every~$\epsilon>0$. For the remainder of the proof, fix~$\epsilon>0$ and choose all constants independently of~$\epsilon$.\medbreak
  There exists a constant~$C_1$ such that
  \begin{equation} \label{eq:proof-properties-ve_1}
    \begin{split}
      \Ltwonorm{\brackets{1+c\brackets{\mathd x}\overline{c}\brackets{\textbf{1}}}w_\epsilon}^2
      &\leq C_1\, \Anorm{\Ltwoscalarproduct{\brackets{1+2c\brackets{\mathd x}\overline{c}\brackets{\textbf{1}}+\norm{\mathd x}^2}\ue}{\ue}}\\
      &\leq 2C_1\, \Anorm{\Ltwoscalarproduct{\brackets{1+c\brackets{\mathd x}\overline{c}\brackets{\textbf{1}}}\ue}{\ue}}\\
      &< 2C_1\, \epsilon^2.
    \end{split}
  \end{equation}
  Here we used in the first step that $\phi\brackets{x}$ is uniformly bounded away from zero, in the second step that~$x$ is $1$-Lipschitz and in the last step that the coefficient of~$1+c\brackets{\mathd x}\overline{c}\brackets{\textbf{1}}$ in \cref{eq:Lichnerowicz-type} is bounded below by~$\tfrac{n^2}{4}\geq 1$. Moreover, \cref{eq:Lichnerowicz-type} yields $\Ltwonorm{\mathcal{P}\ue}\leq\sqrt{\tfrac{n-1}{n}}\,\epsilon$.\medbreak
  It remains to show that~$w_\epsilon$ satisfies the third estimate in \cref{eq:properties-ve}. For every smooth vector field~$X$ on~$V$, we apply the product and chain rules to $\brackets{\nabla_X+\omega\brackets{X}}w_\epsilon$, and use the identity $\phi'\brackets{x}\phi\brackets{x}^{-1}=-\tfrac{2\psi}{n}$ together with the substitutions
  \begin{equation}
    \nabla_X=\mathcal{P}_X-\tfrac{1}{n}c\brackets{X^\flat}\Dirac, \quad
    \Dirac=\CalOp_\psi^\chi-\psi\overline{c}\brackets{\textbf{1}}, \quad \text{and} \quad
    \omega\brackets{X}=-\tfrac{\psi}{n}c\brackets{X^\flat\wedge \mathd x}. 
  \end{equation}
  We obtain
  \begin{equation} \label{eq:proof-properties-ve_2}
    \begin{split}
      \brackets{\nabla_X+\omega\brackets{X}}w_\epsilon
      &=\phi\brackets{x}^{-1/2}\nabla_X\ue-\tfrac{1}{2}\phi'\brackets{x}\phi\brackets{x}^{-3/2}\mathd x\brackets{X}\ue+\phi\brackets{x}^{-1/2}\omega\brackets{X}\ue\\
      &=\phi\brackets{x}^{-1/2}\sqbrackets[\big]{\mathcal{P}_X-\tfrac{1}{n}c\brackets{X^\flat}\CalOp_\psi^\chi+\tfrac{\psi}{n}
      \brackets{c\brackets{X^\flat}\overline{c}\brackets{\textbf{1}}\underbrace{-c\brackets{X^\flat\wedge \mathd x}+\mathd x\brackets{X}}_{= \, -c\brackets{X^\flat}c\brackets{\mathd x}}}}\ue \\
      &= \phi\brackets{x}^{-1/2}\sqbrackets[\big]{\mathcal{P}_X-\tfrac{1}{n}c\brackets{X^\flat}\CalOp_\psi^\chi+\tfrac{\psi}{n}
      c\brackets{X^\flat}\overline{c}\brackets{\textbf{1}}\brackets{1+c\brackets{\mathd x}\overline{c}\brackets{\textbf{1}}}}\ue.
    \end{split}
  \end{equation}
  Evaluating \cref{eq:proof-properties-ve_2} on the vectors of a local orthonormal frame and taking the $\Ltwo$-norm of the resulting tensor identity, we obtain from \cref{prop:Lichnerowicz} and \cref{eq:proof-properties-ve_1} the estimate
  \begin{equation}
    \begin{split}
      \Ltwonorm{\brackets{\nabla+\omega}w_\epsilon}
      &\leq C_2\brackets[\big]{\Ltwonorm{\mathcal{P}\ue}+\Ltwonorm{\CalOp_\psi^\chi\ue}
      +\Ltwonorm{\brackets{1+c\brackets{\mathd x}\overline{c}\brackets{\textbf{1}}}w_\epsilon}}\\
      &\leq C_3\,\epsilon
    \end{split}
  \end{equation}
  for suitable constants~$C_2$ and~$C_3$. Since~$\Ltwonorm{w_\epsilon}\geq 1$, the sections~$\ve\coloneqq\Ltwonorm{w_\epsilon}^{-1}w_\epsilon$ satisfy \cref{eq:properties-ve} for a suitable constant~$C$, and the lemma is proved.
\end{proof}
For every state~$\rho$ of~$\A$ and all $u,v\in\Cinfty\brackets{V,\SpinBdl}$, the Cauchy--Schwarz inequality for the positive semidefinite form $\rho\brackets{\scalarproduct{\placeholder}{\placeholder}_p}$, followed by the Cauchy--Schwarz inequality on~$V$, yields
\begin{equation}
  \int_V \abs[\big]{\rho\brackets{\scalarproduct{u}{v}_p}}\intmathd p
  \leq \rho\brackets[\big]{\Ltwoabs{u}^2}^{1/2}
       \rho\brackets[\big]{\Ltwoabs{v}^2}^{1/2}
  \leq \Ltwonorm{u}\Ltwonorm{v}.
\end{equation}
Hence, the scalar-valued pairing $\brackets{u,v}\mapsto\rho\brackets{\scalarproduct{u}{v}_{\placeholder}}$ extends continuously to a pairing $\Ltwo\times\Ltwo\to\Lsp^1\brackets{V,\C}$. Applying the same estimate to both terms in the product rule for the metric connection~$\nabla$ shows that this pairing maps $\Hsp^1\times\Hsp^1$ continuously into~$W^{1,1}\brackets{V,\C}$ and that the product rule holds weakly. We use the same notation for the extended pairing. \medbreak
In the next lemma, we show that, after applying suitable states, the squared norms of the sections in \cref{lem:existence-ve} converge in~$\Lsp^1$ to a constant.
\begin{lem} \label{lem:ve-almost constant}
  Let~$\set{\ve}_{\epsilon>0}$ be a family as in \cref{lem:existence-ve}. Then there exists for every $\epsilon>0$ a state $\rho_\epsilon\colon \A\to \C$ of the $\Cstar$-algebra~$\A$ such that
  \begin{equation}
    \rho_\epsilon\brackets{\abs{\ve}^2_{\placeholder}}\To{\epsilon \to 0} \vol\brackets{V}^{-1} \quad \text{in } \Lsp^1\brackets{V,\R}.
  \end{equation}
\end{lem}
\begin{proof}
  Fix some $\epsilon>0$ and let~$\rho$ be a state of the $\Cstar$-algebra~$\A$. We calculate for every vector field~$X$
  \begin{equation} \label{eq:proof-key-lemma_1}
    \begin{split}
      \int_V \nabla_X \rho\brackets{\abs{\ve}^2_{\placeholder}} \intmathd p
      &= \rho\brackets[\Big]{\Ltwoscalarproduct{\nabla_X \ve}{\ve}+\Ltwoscalarproduct{\ve}{\nabla_X \ve}}\\
      &= \rho\brackets[\Big]{\Ltwoscalarproduct{\brackets{\nabla_X+\omega\brackets{X}} \ve}{\ve}+\Ltwoscalarproduct{\ve}{\brackets{\nabla_X+\omega\brackets{X}} \ve}}\\
      &\leq 2\Ltwonorm{\brackets{\nabla_X+\omega\brackets{X}}\ve} \Ltwonorm{\ve}.
    \end{split}
  \end{equation}
  Here we used that the connection~$\nabla$ is metric and that~$\omega\brackets{X}$ is skew-adjoint. In the last step, we used the Cauchy--Schwarz inequality. We take in \cref{eq:proof-key-lemma_1} the supremum over all smooth vector fields~$X$ with $\norm{X}_{\Linfty}\leq 1$ and obtain
  \begin{equation} \label{eq:proof-key-lemma_12}
    \norm{\nabla \rho\brackets{\abs{\ve}^2_{\placeholder}}}_{\Lsp^1}
    =\sup_{\norm{X}_{\Linfty}\leq 1} \int_V \nabla_X \rho\brackets{\abs{\ve}^2_{\placeholder}} \intmathd p
    \leq 2\Ltwonorm{\brackets{\nabla+\omega}\ve} \Ltwonorm{\ve}.
  \end{equation}
  Applying the Poincaré inequality on the connected manifold~$V$ and using \cref{eq:proof-key-lemma_12} and \cref{eq:properties-ve}, we obtain
  \begin{equation} \label{eq:proof-key-lemma_2}
    \begin{split}
      \norm{\rho\brackets{\abs{\ve}^2_{\placeholder}}-\rho\brackets{\overline{v}_\epsilon}}_{\Lsp^1}
      &\leq C_V\,\norm{\nabla\rho\brackets{\abs{\ve}^2_{\placeholder}}}_{\Lsp^1}\\
      &\leq 2\,C_V\,\Ltwonorm{\brackets{\nabla+\omega}\ve}\Ltwonorm{\ve}
      \leq 2\,C_V\,C\,\epsilon,
    \end{split}
  \end{equation}
  where $\overline{v}_\epsilon\coloneqq\tfrac{1}{\vol\brackets{V}}\Ltwoabs{\ve}^2\in\A$. Thus, $\rho\brackets{\overline{v}_\epsilon}$ is the mean of~$\rho\brackets{\abs{\ve}^2_{\placeholder}}$. The constant~$C_V$ depends only on~$\brackets{V,g}$. We now choose a state~$\rho_\epsilon$ of~$\A$ such that
  \begin{equation}
    \rho_\epsilon\brackets[\big]{\Ltwoabs{\ve}^2}=\Anorm[\big]{\Ltwoabs{\ve}^2}=\Ltwonorm{\ve}^2=1, 
  \end{equation}
  and obtain by \cref{eq:proof-key-lemma_2} the convergence as stated in the lemma.
\end{proof}
\begin{lem} \label{lem:dx-lipschitz-1-and-hessian-identity}
  Let~$\set{\ve}_{\epsilon>0}$ be a family as in \cref{lem:existence-ve}. Then $\norm{\mathd x}=1$ almost everywhere, and
  \begin{equation}
    \Ltwoscalarproduct{\mathd x}{\divergence T}=\Ltwoscalarproduct{\tfrac{2\psi}{n}\brackets{g-\mathd x\otimes \mathd x}}{T}
  \end{equation}
  for every smooth $2$-tensor~$T$ compactly supported in the interior of~$V$.
\end{lem}
\begin{proof}[Proof of \cref{lem:dx-lipschitz-1-and-hessian-identity}]
  Let~$\set{\ve}_{\epsilon>0}$ be a family of $\Hsp^1$-sections as in \cref{lem:existence-ve}, and let~$\set{\rho_\epsilon}_{\epsilon>0}$ be a corresponding family of states as in \cref{lem:ve-almost constant}.\medbreak
  For~$h\coloneqq 1-\norm{\mathd x}\in\Linfty\brackets{V,\sqbrackets{0,1}}$, we have by \cref{eq:clifford-multiplication-lower-bound}
  \begin{equation}
    \brackets{1+c\brackets{\mathd x}\overline{c}\brackets{\textbf{1}}}^2-h^2
    =2\brackets{c\brackets{\mathd x}\overline{c}\brackets{\textbf{1}}+\norm{\mathd x}}
    \geq 0
  \end{equation}
  almost everywhere. Hence, the second estimate in \cref{eq:properties-ve} yields
  \begin{equation}
    \Ltwonorm{h\ve}^2
    \leq\Ltwonorm{\brackets{1+c\brackets{\mathd x}\overline{c}\brackets{\textbf{1}}}\ve}^2
    \leq C^2\,\epsilon^2.
  \end{equation}
  Since~$h^2\in\Linfty\brackets{V,\sqbrackets{0,1}}$, it follows from \cref{lem:ve-almost constant} that
  \begin{equation}
      \tfrac{1}{\vol\brackets{V}}\Ltwonorm{h}^2
      =\lim_{\epsilon\to 0}\int_V h^2\brackets{p}\,\rho_\epsilon\brackets{\abs{\ve}^2_p}\intmathd p
      =\lim_{\epsilon\to 0}\rho_\epsilon\brackets[\big]{\Ltwoabs{h\ve}^2}
      \leq\lim_{\epsilon\to 0}\Ltwonorm{h\ve}^2=0.
  \end{equation}
  Thus, $\norm{\mathd x}=1$ almost everywhere, which proves the first part of the lemma.\medbreak
  For the proof of the second part of the lemma, we define
  \begin{equation}
    \alpha_\epsilon\brackets{X}\coloneqq
    -\rho_\epsilon\brackets[\big]{\scalarproduct{c\brackets{X^\flat}\overline{c}\brackets{\textbf{1}}\ve}{\ve}_{\placeholder}}
    \quad\text{for }X\in\Cinfty\brackets{V,TV}.
  \end{equation}
  Since multiplication by $c\brackets{X^\flat}\overline{c}\brackets{\textbf{1}}$ preserves~$\Hsp^1$ for every smooth vector field~$X$, it follows from the product rule above that $\alpha_\epsilon\in W^{1,1}\brackets{V,T^*V}$. We show
  \begin{enumerate}
    \item \label{item1:have-to-show}
      $\alpha_\epsilon \To{\epsilon\to 0} \tfrac{\mathd x}{\vol\brackets{V}}$ in $\Lsp^1\brackets{V,T^*V}$ and
    \item \label{item2:have-to-show}
      $\nabla \alpha_\epsilon \To{\epsilon \to 0} -\tfrac{1}{\vol\brackets{V}}\tfrac{2\psi}{n}\brackets{g-\mathd x\otimes \mathd x}$ in $\Lsp^1\brackets{V,T^*V\otimes T^*V}$.
  \end{enumerate}
  Integration by parts yields 
  \begin{equation}
    \int_V\scalarproduct{\alpha_\epsilon}{\divergence T}_p\intmathd p
    =-\int_V\scalarproduct{\nabla\alpha_\epsilon}{T}_p\intmathd p
  \end{equation}
  for every smooth $2$-tensor~$T$ compactly supported in the interior of~$V$ and all~$\epsilon>0$. Passing to the limit as~$\epsilon\to 0$ therefore proves the second part of the lemma once we have established (\ref{item1:have-to-show}) and~(\ref{item2:have-to-show}).\medbreak
  (\ref{item1:have-to-show})
  Let~$X$ be a vector field on~$V$ with $\norm{X}_{\Linfty}\leq 1$. The Clifford relation
  \begin{equation}
    c\brackets{X^\flat}\overline{c}\brackets{\textbf{1}}c\brackets{\mathd x}\overline{c}\brackets{\textbf{1}}
    +c\brackets{\mathd x}\overline{c}\brackets{\textbf{1}}c\brackets{X^\flat}\overline{c}\brackets{\textbf{1}}
    =2\mathd x\brackets{X}
  \end{equation}
  implies
  \begin{equation} \label{eq:proof-Hession-lemma-0}
    \begin{split}
      c\brackets{X^\flat}\overline{c}\brackets{\textbf{1}}+\mathd x\brackets{X}
      =\tfrac{1}{2}\brackets[\big]{
      c\brackets{X^\flat}\overline{c}\brackets{\textbf{1}}
      \brackets{1+c\brackets{\mathd x}\overline{c}\brackets{\textbf{1}}}
      +\brackets{1+c\brackets{\mathd x}\overline{c}\brackets{\textbf{1}}}
      c\brackets{X^\flat}\overline{c}\brackets{\textbf{1}}}.
    \end{split}
  \end{equation}
  Using that both $c\brackets{X^\flat}\overline{c}\brackets{\textbf{1}}$ and $c\brackets{\mathd x}\overline{c}\brackets{\textbf{1}}$ are self-adjoint, the Cauchy--Schwarz inequality and \cref{lem:existence-ve}, we obtain
  \begin{equation} \label{eq:proof-Hession-lemma-1}
    \begin{split}
      \int_V \brackets[\Big]{\rho_\epsilon\brackets{\abs{\ve}^2_p}\mathd_p x\brackets{X_p}
      -\alpha_\epsilon\brackets{X_p}}\intmathd p
      &=\rho_\epsilon\brackets[\big]{\Ltwoscalarproduct{
      \brackets{c\brackets{X^\flat}\overline{c}\brackets{\textbf{1}}+\mathd x\brackets{X}}\ve}{\ve}}\\
      &\leq \Anorm{\Ltwoscalarproduct{
      \brackets{1+c\brackets{\mathd x}\overline{c}\brackets{\textbf{1}}}\ve}{
      c\brackets{X^\flat}\overline{c}\brackets{\textbf{1}}\ve}}\\
      &\leq
      \Ltwonorm{c\brackets{X^\flat}\overline{c}\brackets{\textbf{1}}\ve}
      \Ltwonorm{\brackets{1+c\brackets{\mathd x}\overline{c}\brackets{\textbf{1}}}\ve}\\
      &< C\epsilon
    \end{split}
  \end{equation}
  for all $\epsilon>0$. Taking the supremum over all vector fields~$X$ with $\norm{X}_{\Linfty}\leq 1$ in \cref{eq:proof-Hession-lemma-1}, we obtain together with $\norm{\mathd x}_{\Linfty}\leq 1$ and \cref{lem:ve-almost constant}
  \begin{equation}
    \norm[\big]{\alpha_\epsilon-\tfrac{\mathd x}{\vol\brackets{V}}}_{\Lsp^1}
    \leq \norm[\big]{\alpha_\epsilon-\rho_\epsilon\brackets{\abs{\ve}^2_{\placeholder}}\mathd x}_{\Lsp^1}+
    \norm[\big]{\rho_\epsilon\brackets{\abs{\ve}^2_{\placeholder}}
    -\tfrac{1}{\vol\brackets{V}}}_{\Lsp^1}
    \To{\epsilon\to 0}0,
  \end{equation}
  which proves~(\ref{item1:have-to-show}).\medbreak
  (\ref{item2:have-to-show})
  Let~$X$ and~$Y$ be vector fields on~$V$ with $\norm{X}_{\Linfty}\leq 1$ and $\norm{Y}_{\Linfty}\leq 1$. We first calculate
  \begin{equation}
    \begin{split}
      \brackets{\nabla_Y\alpha_\epsilon}\brackets{X}
      &=Y\brackets{\alpha_\epsilon\brackets{X}}-\alpha_\epsilon\brackets{\nabla_Y X}\\
      &=-\rho_\epsilon\brackets[\big]{
      \scalarproduct{c\brackets{X^\flat}\overline{c}\brackets{\textbf{1}}\ve}{\nabla_Y\ve}
      +\scalarproduct{\nabla_Y\ve}{c\brackets{X^\flat}\overline{c}\brackets{\textbf{1}}\ve}}\\
      &=-\rho_\epsilon\brackets[\big]{
      \scalarproduct{c\brackets{X^\flat}\overline{c}\brackets{\textbf{1}}\ve}{\brackets{\nabla_Y+\omega\brackets{Y}}\ve}
      +\scalarproduct{\brackets{\nabla_Y+\omega\brackets{Y}}\ve}{c\brackets{X^\flat}\overline{c}\brackets{\textbf{1}}\ve}}\\
      &\qquad+\rho_\epsilon\brackets[\big]{\scalarproduct{[c\brackets{X^\flat}\overline{c}\brackets{\textbf{1}},\, \omega\brackets{Y}]\ve}{\ve}}.
    \end{split}
  \end{equation}
  Using the triangle inequality and the Cauchy--Schwarz inequality, we obtain
  \begin{equation} \label{eq:estimate-nabla-alpha}
    \begin{split}
      &\int_V \brackets[\big]{
      \rho_\epsilon\brackets{\abs{\ve}^2_p}\tfrac{2\psi}{n}
      \brackets{g\brackets{X,Y}-\mathd x\brackets{X}\mathd x\brackets{Y}}\big|_p
      +\brackets{\nabla_Y\alpha_\epsilon}\brackets{X}\big|_p}\intmathd p\\
      &\qquad\qquad\qquad\leq\rho_\epsilon\brackets[\big]{\Ltwoscalarproduct{
      \brackets[\big]{\tfrac{2\psi}{n}
      \brackets{g\brackets{X,Y}-\mathd x\brackets{X}\mathd x\brackets{Y}}
      +[c\brackets{X^\flat}\overline{c}\brackets{\textbf{1}},\omega\brackets{Y}]}\ve}{\ve}}\\
      &\qquad\qquad\qquad\quad+2\Ltwonorm{c\brackets{X^\flat}\overline{c}\brackets{\textbf{1}}\ve}
      \Ltwonorm{\brackets{\nabla_Y+\omega\brackets{Y}}\ve}.
    \end{split}
  \end{equation}
  We first calculate the commutator
  \begin{equation}
    [c\brackets{X^\flat}\overline{c}\brackets{\textbf{1}},\omega\brackets{Y}]
    =\tfrac{2\psi}{n}\brackets[\big]{
    g\brackets{X,Y}c\brackets{\mathd x}\overline{c}\brackets{\textbf{1}}
    -\mathd x\brackets{X}c\brackets{Y^\flat}\overline{c}\brackets{\textbf{1}}}
  \end{equation}
  and obtain together with the Clifford identity from \cref{eq:proof-Hession-lemma-0} with~$X$ replaced by~$Y$
  \begin{equation} \label{eq:commutator-expansion}
    \begin{split}
      &\tfrac{2\psi}{n}\brackets{g\brackets{X,Y}-\mathd x\brackets{X}\mathd x\brackets{Y}}
      +[c\brackets{X^\flat}\overline{c}\brackets{\textbf{1}},\omega\brackets{Y}]\\
      &\quad=\tfrac{2\psi}{n}g\brackets{X,Y}
      \brackets{1+c\brackets{\mathd x}\overline{c}\brackets{\textbf{1}}}
      -\tfrac{2\psi}{n}\mathd x\brackets{X}
      \brackets{\mathd x\brackets{Y}+c\brackets{Y^\flat}\overline{c}\brackets{\textbf{1}}}\\
      &\quad=\tfrac{2\psi}{n}g\brackets{X,Y}
      \brackets{1+c\brackets{\mathd x}\overline{c}\brackets{\textbf{1}}}
      -\tfrac{\psi}{n}\mathd x\brackets{X}c\brackets{Y^\flat}\overline{c}\brackets{\textbf{1}}
      \brackets{1+c\brackets{\mathd x}\overline{c}\brackets{\textbf{1}}}\\
      &\qquad-\tfrac{\psi}{n}\mathd x\brackets{X}
      \brackets{1+c\brackets{\mathd x}\overline{c}\brackets{\textbf{1}}}
      c\brackets{Y^\flat}\overline{c}\brackets{\textbf{1}}.
    \end{split}
  \end{equation}
  Substituting \cref{eq:commutator-expansion} into \cref{eq:estimate-nabla-alpha} and arguing as in the proof of~(\ref{item1:have-to-show}), we obtain by \cref{lem:existence-ve} an upper bound of~$C\epsilon$ for the left-hand side of \cref{eq:estimate-nabla-alpha}, uniformly for smooth vector fields~$X$ and~$Y$ with $\norm{X}_{\Linfty}\leq 1$ and $\norm{Y}_{\Linfty}\leq 1$. It follows that
  \begin{equation}
    \norm{\nabla\alpha_\epsilon
    +\rho_\epsilon\brackets{\abs{\ve}^2_{\placeholder}}
    \tfrac{2\psi}{n}\brackets{g-\mathd x\otimes\mathd x}}_{\Lsp^1}
    \leq C\epsilon
  \end{equation}
  for all $\epsilon>0$. Together with \cref{lem:ve-almost constant} and the fact that $\psi$ and $\mathd x$ are essentially bounded, this implies the convergence in~(\ref{item2:have-to-show}), and the lemma is proved.
\end{proof}
\begin{proof}[Proof of \cref{MainThm}]
  Since $V$ is a $\KO$-band, the index formula in \cref{eq:index-theorem} yields that the odd Real self-adjoint and regular Fredholm operator
  \begin{equation} \label{eq:final_proof_1}
    \CalOp_\psi^\chi\colon \Hsp^1\brackets{V,\SpinBdl;B_\chi} \To{} \Ltwo\brackets{V,\SpinBdl}
  \end{equation}
  has a non-trivial index in~$\KO_{n-1}\brackets{\Cstar\pi_1\brackets{V}}$. Hence, by \cref{cor:existence_ue}, there exists a family $\set{\ue}_{\epsilon>0}\subset\Hsp^1\brackets{V,\SpinBdl;B_\chi}$ satisfying $\Ltwonorm{\ue}=1$ and $\Ltwonorm{\CalOp_\psi^\chi\ue}<\epsilon$ for all~$\epsilon>0$. By \cref{lem:existence-ve,lem:dx-lipschitz-1-and-hessian-identity}, we obtain
  \begin{equation} \label{eq:final_proof_2}
    \norm{\mathd_p x}=1 \quad\text{and}\quad
    \Ltwoscalarproduct{\mathd x}{\divergence T}
    =\Ltwoscalarproduct{\tfrac{2\psi}{n}\brackets{g-\mathd x\otimes\mathd x}}{T}
  \end{equation}
  for almost every~$p\in V$ and every smooth $2$-tensor~$T$ compactly supported in the interior of~$V$. The second identity in \cref{eq:final_proof_2} gives
  \begin{equation}
    \nabla^2 x=-\tfrac{2\psi}{n}\brackets{g-\mathd x\otimes\mathd x}
  \end{equation}
  in the sense of distributions in the interior of~$V$. Since the right-hand side is locally essentially bounded, the coordinate expression for the Hessian gives $x\in W^{2,\infty}_{\mathrm{loc}}\brackets{\interior{V}}$. As $\psi=\tfrac{n}{2}\tan\brackets{\tfrac{n}{2}x}$ is a smooth function of~$x$ on the prescribed range, iteration yields smoothness in the interior of~$V$. By construction, $x$ is already smooth near~$\partial V$. Thus, $\norm{\mathd x}=1$ and the Hessian equation holds everywhere. Hence, \cref{lem:rigidity} implies that~$\brackets{V,g}$ is isometric to the warped product given in \cref{MainThm}.\medbreak
  Since~$V$ is connected, the product decomposition shows that~$\partial_-V$ is connected. The scalar curvature formula for warped products gives
  \begin{equation}
    n\brackets{n-1}\leq\scal_g
    =\frac{\scal_{g_0}}{\phi^2}+n\brackets{n-1},
  \end{equation}
  hence $\scal_{g_0}\geq 0$. The index condition~\eqref{eq:index-hypothesis} implies that the Rosenberg index of~$\partial_-V$ does not vanish \cite[cf.][Proposition~2.7]{Tony2025a}. We obtain by \cite[Theorem~A]{Tony2025b} that~$g_0$ is Ricci-flat and that~$\brackets{\partial_-V,g_0}$ carries a non-trivial parallel spinor on a finite Riemannian covering, and the theorem is proved.
\end{proof}
\section{Proof of \texorpdfstring{\cref{thm:example}}{Theorem E}}
In this section, we prove \cref{thm:example}. In \cref{prop:G-to-M}, we give a general criterion for constructing the desired manifolds from a finitely presented group~$G$ and a distinguished element~$b\in G$. We then apply this criterion to an infinite family of Baumslag--Solitar groups.
\begin{prop} \label{prop:G-to-M}
  Let~$G$ be a finitely presented group and~$b\in G$. Suppose the following conditions hold.
  \begin{enumerate}
    \item \label{item1:prop:G-to-M}
      The canonical unitary~$u_b\in\Cstar G$ represents a non-zero class in~$K_1\brackets{\Cstar G}$.
    \item \label{item:2prop:G-to-M}
      For every finite-dimensional unitary representation~$\rho$ of~$G$, we have~$-1\notin\operatorname{spec}\brackets{\rho\brackets{b}}$.
  \end{enumerate}
  Then, for every integer~$n\geq 4$, there exists a closed connected spin manifold~$M$ of dimension~$n$ with fundamental group~$G\times\mathbb{Z}^{n-1}$ satisfying the properties~(\ref{thm:example-item1})--(\ref{thm:example-item3}) of \cref{thm:example}.
\end{prop}
We prove the proposition in four lemmas. We first construct the manifold~$M$ in \cref{lem:construction-M} following \textcite[Example~2.2]{Schick1998}, replacing the cyclic factor~$\mathbb{Z}/3\mathbb{Z}$ by~$G$ and its standard generator by~$b$. We then verify the properties~(\ref{thm:example-item1})--(\ref{thm:example-item3}) in \cref{thm:example} for the manifold~$M$ in \cref{lem:proof-thm-example-1}, \cref{lem:proof-thm-example-2} and \cref{lem:proof-thm-example-3}, respectively.\medbreak
Throughout the proof of \cref{prop:G-to-M}, fix an integer~$n\geq 4$ and a pair~$\brackets{G,b}$ satisfying the hypotheses of the proposition. Set~$\Gamma=G\times\mathbb{Z}^{n-1}$ and identify~$B\Gamma$ with~$BG\times T^{n-1}$. Choose a based loop~$\ell_b\colon S^1\to BG$ representing~$b$ under the canonical identification~$\pi_1\brackets{BG}\cong G$ and consider the map
\begin{equation}
  f=\ell_b\times\id_{T^{n-1}}\colon T^n=S^1\times T^{n-1}\to B\Gamma.
\end{equation}
We equip~$B\Gamma=BG\times T^{n-1}$ with the base point~$\brackets{\ell_b\brackets{1},1}$, equip~$T^n$ with the product of the spin structure on~$S^1$ induced by~$D^2$ and a fixed spin structure on~$T^{n-1}$, and denote by~$\Omega_n^{\Spin}\brackets{B\Gamma}$ the group of spin bordism classes of closed $n$-dimensional spin manifolds equipped with a continuous map to~$B\Gamma$.
\begin{lem} \label{lem:construction-M}
  There exists a closed connected spin manifold~$M$ of dimension~$n$ with fundamental group~$\Gamma$ and classifying map~$c\colon M\to B\Gamma$, together with a spin bordism~$W$ over~$B\Gamma$ from~$\brackets{T^n,f}$ to~$\brackets{M,c}$. The bordism~$W$ can be obtained from~$T^n\times\sqbrackets{0,1}$ by attaching only handles of index one and two. In particular,
  \begin{equation} \label{eq:example-bordism}
    \sqbrackets{M,c}=\sqbrackets{T^n,f}\in \Omega_n^{\Spin}\brackets{B\Gamma}.
  \end{equation}
\end{lem}
\begin{proof}
  We construct~$W$ in two steps, starting with the product spin bordism~$W_0=T^n\times\sqbrackets{0,1}$ equipped with the map~$F_0\colon W_0\to B\Gamma$ given by~$F_0\brackets{x,t}=f\brackets{x}$. The restriction of~$F_0$ to the upper boundary induces the homomorphism
  \begin{equation}
    f_*\colon \mathbb{Z}\times\mathbb{Z}^{n-1}\to G\times\mathbb{Z}^{n-1},
    \quad \brackets{k,v}\mapsto\brackets{b^k,v}.
  \end{equation}
  Since~$G$ is finitely presented, we may write
  \begin{equation}
    G=F\brackets{a_1,\ldots,a_m,b}/\langle\!\langle r_1,\ldots,r_\ell\rangle\!\rangle,
  \end{equation}
  where~$F\brackets{a_1,\ldots,a_m,b}$ denotes the free group on~$m+1$ generators and the last generator represents the distinguished element~$b\in G$. In the first step, we attach a handle of index one to the upper boundary of~$W_0$ for each of the generators~$a_1,\ldots,a_m$ and extend~$F_0$ so that the induced homomorphism on fundamental groups of the resulting upper boundary is surjective. In the second step, we attach handles of index two to impose the relations~$r_1,\ldots,r_\ell$ and the commutation relations between the generators~$a_1,\ldots,a_m$ and the standard generators of~$\mathbb{Z}^{n-1}$, making the induced homomorphism injective as well. We illustrate both steps in the case where~$G=\langle a,b\mid r\brackets{a,b}=e\rangle$.\medbreak
  \textit{Step 1.} Choose an embedded closed $n$-disk~$D\subset T^n\times\set{1}$. After a homotopy of~$F_0$ relative to the lower boundary, we may assume that~$F_0$ maps~$D$ to the base point of~$B\Gamma$. We attach a handle~$D^1\times D^n$ of index one along two disjoint embedded closed $n$-disks in the interior of~$D$ in such a way that the orientation extends. Since the attaching disks are contractible, the spin structure on~$W_0$ extends over the handle. Denote the resulting spin bordism by~$W_1$ and its upper boundary by~$M_1$. We extend~$F_0$ to a map~$F_1\colon W_1\to B\Gamma$ by mapping the handle via the projection onto~$D^1$ followed by a based loop in~$B\Gamma$ representing~$\brackets{a,0}\in\Gamma$. Since~$M_1\cong T^n\#\brackets{S^1\times S^{n-1}}$, the Seifert--van Kampen theorem yields
  \begin{equation}
    \pi_1\brackets{M_1}\cong\mathbb{Z}^n\ast\langle a\rangle.
  \end{equation}
  By construction, the map~$f_1\coloneqq\restrict{F_1}{M_1}$ induces the homomorphism
  \begin{equation}
    \brackets{f_1}_*\colon\mathbb{Z}^n\ast\langle a\rangle\to\Gamma,
    \quad \brackets{k,v}\mapsto\brackets{b^k,v},
    \quad a\mapsto\brackets{a,0},
  \end{equation}
  which is surjective since~$a$ and~$b$ generate~$G$.\medbreak
    \textit{Step 2.} Denote by~$b,z_1,\ldots,z_{n-1}$ the standard generators of~$\mathbb{Z}^n$. Since these generators already commute with each other, the presentation of~$G$ yields
  \begin{equation}
    \ker\brackets{f_1}_*
    =\langle\!\langle r\brackets{a,b},\sqbrackets{a,z_1},\ldots,\sqbrackets{a,z_{n-1}}\rangle\!\rangle.
  \end{equation}
  Since~$n\geq 4$, we may represent the free homotopy classes of these~$n$ elements by pairwise disjoint smoothly embedded circles in~$M_1$. Their normal bundles are orientable and hence trivial. We attach a handle~$D^2\times D^{n-1}$ of index two along a tubular neighborhood of each of these circles, choosing the framings in such a way that the spin structure on~$W_1$ extends over the handles. This is possible since changing the framing by the non-trivial element of~$\pi_1\brackets{\mathrm{SO}\brackets{n-1}}\cong\mathbb{Z}/2\mathbb{Z}$ interchanges the two spin structures induced on the circle. Denote the resulting spin bordism by~$W$ and its upper boundary by~$M$. Since each of the attaching circles represents an element of~$\ker\brackets{f_1}_*$, the map~$F_1$ extends to a map~$F\colon W\to B\Gamma$. Since the attaching circles have codimension at least three in~$M_1$, removing their open tubular neighborhoods does not change the fundamental group. Hence, the Seifert--van Kampen theorem yields
  \begin{equation}
    \pi_1\brackets{M}\cong
    \pi_1\brackets{M_1}/\ker\brackets{f_1}_*
    \cong\Gamma.
  \end{equation}
  By construction, the latter isomorphism is induced by~$c\coloneqq\restrict{F}{M}$. In particular,~$c$ is a classifying map and~$W$ is the desired spin bordism over~$B\Gamma$.
\end{proof}
For the following three lemmas, let~$M$, $c$ and~$W$ be as in \cref{lem:construction-M} and identify~$\pi_1\brackets{M}$ with~$\Gamma$ via~$c_*$.
\begin{lem} \label{lem:proof-thm-example-1}
  The Rosenberg index of~$M$ is non-zero.
\end{lem}
\begin{proof}
  It suffices to show that the complex Rosenberg index~$\alpha_{\C}\brackets{M}$ is non-zero. Denote by~$\varphi\colon\Cstar\mathbb{Z}^n\to\Cstar\Gamma$ the homomorphism induced by~$f_*$ and by~$\varphi_b\colon\Cstar\mathbb{Z}\to\Cstar G$ the homomorphism induced by~$k\mapsto b^k$. Since~$f_*\brackets{k,v}=\brackets{b^k,v}$, we have~$\varphi=\varphi_b\otimes\id_{\Cstar\mathbb{Z}^{n-1}}$. We calculate
  \begin{equation}
    \begin{split}
      \alpha_{\C}\brackets{M}
      &=\varphi_*\brackets{\alpha_{\C}\brackets{S^1}
        \boxtimes\alpha_{\C}\brackets{T^{n-1}}}\\
      &=\pm\sqbrackets{u_b}\boxtimes\alpha_{\C}\brackets{T^{n-1}}
        \in K_n\brackets{\Cstar\Gamma}.
    \end{split}
  \end{equation}
  Here we used in the first equality~\eqref{eq:example-bordism}, bordism invariance and naturality of the higher index, and the product formula for the complex Rosenberg index \cite[Proposition~4.2]{Hanke2015}. In the second equality, we used naturality of the external product and the identities~$\varphi_b\brackets{u_1}=u_b$ and~$\alpha_{\C}\brackets{S^1}=\pm\sqbrackets{u_1}$. The latter holds since both classes generate~$K_1\brackets{\Cstar\mathbb{Z}}\cong\mathbb{Z}$. For~$\alpha_{\C}\brackets{S^1}$, this follows from the same proposition and for~$\sqbrackets{u_1}$ from the fact that the canonical unitary~$u_1$ corresponds under the Fourier isomorphism~$\Cstar\mathbb{Z}\cong C\brackets{S^1}$ to the function~$z\mapsto z$ of winding number one. Moreover, by iterated application of \cite[Proposition~4.2]{Hanke2015}, the homomorphism
  \begin{equation}
    K_1\brackets{\Cstar G}\to K_n\brackets{\Cstar\Gamma},
    \quad x\mapsto x\boxtimes\alpha_{\C}\brackets{T^{n-1}},
  \end{equation}
  is injective. Hence, the claim follows from hypothesis~(\ref{item1:prop:G-to-M}) of \cref{prop:G-to-M}.
\end{proof}
\begin{lem} \label{lem:proof-thm-example-2}
  The manifold~$M$ is rationally inessential and all its rational Pontryagin classes of positive degree vanish. In particular,~$M$ is not $\widehat{A}$-area-enlargeable and hence not enlargeable.
\end{lem}
\begin{proof}
  Recall that~$M$ is called \textit{rationally inessential} if the classifying map~$c\colon M\to B\Gamma$ of its universal covering maps its rational fundamental class~$\sqbrackets{M}$ to zero. By the Hurewicz theorem and the universal coefficient theorem, we have~$H_1\brackets{BG,\mathbb{Q}}\cong G_{\mathrm{ab}}\otimes\mathbb{Q}$, where~$G_{\mathrm{ab}}$ denotes the abelianization of~$G$. Under this identification, the class~$\sqbrackets{b}\coloneqq\brackets{\ell_b}_*\sqbrackets{S^1}$ corresponds to the image of~$b$ under the canonical homomorphism~$G\to G_{\mathrm{ab}}\otimes\mathbb{Q}$. We first show that~$\sqbrackets{b}=0$. Indeed, otherwise there exists a group homomorphism~$\lambda\colon G\to\mathbb{Q}$ satisfying~$\lambda\brackets{b}=1$. Then the one-dimensional unitary representation
  \begin{equation}
    \rho\colon G\to\mathrm{U}\brackets{1},
    \quad g\mapsto e^{\pi i\lambda\brackets{g}}
  \end{equation}
  satisfies~$\rho\brackets{b}=-1$, contradicting hypothesis~(\ref{item:2prop:G-to-M}) of \cref{prop:G-to-M}. Hence, by~\eqref{eq:example-bordism}, we obtain
  \begin{equation}
    c_*\sqbrackets{M}
    =f_*\sqbrackets{T^n}
    =\brackets{\ell_b}_*\sqbrackets{S^1}\times\sqbrackets{T^{n-1}}
    =\sqbrackets{b}\times\sqbrackets{T^{n-1}}
    =0\in H_n\brackets{B\Gamma,\mathbb{Q}},
  \end{equation}
  showing that~$M$ is rationally inessential.\medbreak
  We show next that all rational Pontryagin classes of positive degree vanish. By \cref{lem:construction-M}, the bordism~$W$ is obtained from~$T^n\times\sqbrackets{0,1}$ by attaching only handles of index one and two. Hence, the pair~$\brackets{W,T^n}$ has the homotopy type of a relative CW-complex with relative cells only in dimensions one and two. In particular, $H^j\brackets{W,T^n;\mathbb{Q}}=0$ for all~$j\geq 3$. By the long exact cohomology sequence of the pair~$\brackets{W,T^n}$, the restriction map
  \begin{equation}
    H^{4i}\brackets{W,\mathbb{Q}}\to H^{4i}\brackets{T^n,\mathbb{Q}}
  \end{equation}
  is an isomorphism for every~$i\geq 1$. Since~$T^n$ is parallelizable, we have~$\restrict{p_i\brackets{TW}}{T^n}=p_i\brackets{TT^n}=0$, hence~$p_i\brackets{TW}=0$. Restricting to the other boundary component yields~$p_i\brackets{TM}=0$ for every~$i\geq 1$.\medbreak
  It remains to show that~$M$ is not $\widehat{A}$-area-enlargeable. Let~$\pi\colon\overline{M}\to M$ be a covering and~$h\colon\overline{M}\to S^k$, $1\leq k\leq n$, a smooth map which is constant outside a compact set. Choose a regular value~$y\in S^k$, different from the constant value at infinity if~$\overline{M}$ is noncompact. Then~$F\coloneqq h^{-1}\brackets{y}$ is compact, and the $\widehat{A}$-degree of~$h$ equals~$\widehat{A}\brackets{F}$ \cite[cf.][Section~4]{Zeidler2020}. Since~$\mathd h$ identifies the normal bundle of~$F$ with the trivial bundle with fiber~$T_yS^k$, we have $TF\oplus\underline{\R}^{\,k}\cong\restrict{T\overline{M}}{F}$. Consequently, we obtain
  \begin{equation}
    p_i\brackets{TF}
    =\restrict{p_i\brackets{T\overline{M}}}{F}
    =\restrict{\pi^*p_i\brackets{TM}}{F}
    =0
  \end{equation}
  for every~$i\geq 1$. Consequently, the $\widehat{A}$-degree of~$h$ vanishes for~$k<n$ and coincides with the ordinary mapping degree for~$k=n$. Thus, if~$M$ were $\widehat{A}$-area-enlargeable, it would be area-enlargeable and hence rationally essential by \cite[Theorem~1.3]{Hanke2007}, a contradiction.
\end{proof}
\begin{lem} \label{lem:proof-thm-example-3}
  Let~$\set{\rho_x}_{x\in X}$ be a continuous family of finite-dimensional orthogonal or unitary representations of~$\Gamma$ parametrized by a compact Hausdorff space~$X$. Then the family~$\set{\rho_x\circ f_*}_{x\in X}$ of representations of~$\mathbb{Z}^n$ is homotopic to a family factoring through the projection~$\mathbb{Z}^n\to\mathbb{Z}^{n-1}$ onto the last~$n-1$ factors. In particular, the family index of the spin Dirac operator on~$M$ twisted by the family of flat vector bundles associated with~$\set{\rho_x}_{x\in X}$ vanishes.
\end{lem}
\begin{proof}
  For~$x\in X$ and~$v\in\mathbb{Z}^{n-1}$, set
  \begin{equation}
    U_x\coloneqq\rho_x\brackets{b,0}
    \quad\text{and}\quad
    V_x\brackets{v}\coloneqq\rho_x\brackets{e,v}.
  \end{equation}
  By hypothesis~(\ref{item:2prop:G-to-M}) of \cref{prop:G-to-M} applied to the restriction of~$\rho_x$ to~$G$, taking its complexification in the orthogonal case, we have~$-1\notin\operatorname{spec}\brackets{U_x}$. Thus, $\id+tU_x$ is invertible for~$t=1$ and also for~$0\leq t<1$, since then~$\opnorm{tU_x}<1$. For every~$t\in\sqbrackets{0,1}$, we may therefore define
  \begin{equation}
    U_{x,t}\coloneqq\brackets{U_x+t\id}\brackets{\id+tU_x}^{-1}.
  \end{equation}
  The identity
  \begin{equation}
    \brackets{U_x+t\id}^*\brackets{U_x+t\id}
    =\brackets{\id+tU_x}^*\brackets{\id+tU_x}
  \end{equation}
  shows that~$U_{x,t}$ is orthogonal or unitary, respectively. Moreover, $U_{x,t}$ depends continuously on~$\brackets{x,t}$ and satisfies $U_{x,0}=U_x$ and~$U_{x,1}=\id$. Since~$U_x$ commutes with~$V_x\brackets{v}$ for all~$v\in\mathbb{Z}^{n-1}$, so does~$U_{x,t}$. Consequently,
  \begin{equation}
    \rho_{x,t}\brackets{k,v}\coloneqq
    U_{x,t}^k V_x\brackets{v}
  \end{equation}
  defines a continuous family of orthogonal or unitary representations of~$\mathbb{Z}^n$ satisfying
  \begin{equation}
    \rho_{x,0}=\rho_x\circ f_*
    \quad\text{and}\quad
    \rho_{x,1}\brackets{k,v}=V_x\brackets{v},
  \end{equation}
  proving the first assertion.\medbreak
  The family~$\set{\rho_x}_{x\in X}$ defines a vector bundle over~$B\Gamma\times X$ by the associated bundle construction. Pulling it back along $F\times\id_X\colon W\times X\to B\Gamma\times X$, where~$F$ is the bordism map in the proof of \cref{lem:construction-M}, gives a bordism of the twisted families on~$T^n$ and~$M$. Hence, by~\eqref{eq:example-bordism} and bordism invariance, the family index on~$M$ coincides with the one on~$T^n$ associated with~$\set{\rho_x\circ f_*}_{x\in X}$. By homotopy invariance, we may replace the latter family by~$\set{\rho_{x,1}}_{x\in X}$. Since it factors through the projection onto the last~$n-1$ factors, the associated bundle extends over~$D^2\times T^{n-1}\times X$ by pullback. The spin structure on the first circle extends over~$D^2$ by construction. Hence, another application of bordism invariance yields the desired vanishing of the family index.
\end{proof}
Together, \cref{lem:construction-M,lem:proof-thm-example-1,lem:proof-thm-example-2,lem:proof-thm-example-3} establish \cref{prop:G-to-M}. We now give a proof of \cref{thm:example}. \medbreak
\begin{proof}[Proof of \cref{thm:example}]
  Fix an integer~$n\geq 4$. For every integer~$k\geq 2$, consider the finitely presented Baumslag--Solitar group
  \begin{equation}
    G_k=\mathrm{BS}\brackets{1,2k}=\langle a,b\mid aba^{-1}=b^{2k}\rangle.
  \end{equation}
  By \cite[Theorem~1]{PooyaValette2018}, the canonical unitary~$u_b\in\Cstar G_k$ represents an element of order~$2k-1$ in~$K_1\brackets{\Cstar G_k}$. Moreover, it follows from \cite[Theorem~3.3]{McLaury2012} that the image of~$b$ under every finite-dimensional unitary representation of~$G_k$ has finite odd order. Thus, the pair~$\brackets{G_k,b}$ satisfies the hypotheses of \cref{prop:G-to-M}.\medbreak
  Consequently, there exists a closed connected spin manifold~$M_k$ of dimension~$n$ with fundamental group~$G_k\times\mathbb{Z}^{n-1}$ satisfying the properties~(\ref{thm:example-item1})--(\ref{thm:example-item3}) of \cref{thm:example}. Finally, abelianizing the above presentation of~$G_k$, we obtain
  \begin{equation}
    H_1\brackets{M_k,\mathbb{Z}}
    \cong\brackets{G_k\times\mathbb{Z}^{n-1}}_{\mathrm{ab}}
    \cong\mathbb{Z}^n\oplus\mathbb{Z}/\brackets{2k-1}\mathbb{Z},
  \end{equation}
  hence the manifolds~$M_k$ are pairwise homotopy inequivalent.
\end{proof}
\begin{rem} \label{rem:flexibility-in-construction-of-M}
  The previous construction of manifolds satisfying the properties in \cref{thm:example} allows for considerable freedom in the choice of the fundamental group. For instance, given any finitely presented group~$H$, we may replace~$G_k$ by~$G_k\times H$ or~$G_k*H$, since in either case the inclusion of~$G_k$ admits a retraction and hence both hypotheses of \cref{prop:G-to-M} are preserved.
\end{rem}
\printbibliography[heading=bibintoc,title={References}]
\end{document}